\documentclass[11pt,a4paper]{article}
\usepackage{amsmath,amssymb,amsthm}
\usepackage[margin=2.5cm]{geometry}
\usepackage{graphicx,enumitem}
\IfFileExists{booktabs.sty}{\usepackage{booktabs}}{\newcommand{\toprule}{\hline}\newcommand{\midrule}{\hline}\newcommand{\bottomrule}{\hline}}
\IfFileExists{placeins.sty}{\usepackage[section]{placeins}}{}
\usepackage{xcolor}
\usepackage[colorlinks,citecolor=blue,linkcolor=blue,urlcolor=blue]{hyperref}

\newtheorem{theorem}{Theorem}[section]
\newtheorem{proposition}[theorem]{Proposition}
\newtheorem{lemma}[theorem]{Lemma}
\newtheorem{corollary}[theorem]{Corollary}
\theoremstyle{definition}

\newtheorem{algorithm}[theorem]{Algorithm}
\theoremstyle{remark}
\newtheorem{remark}[theorem]{Remark}

\newcommand{\R}{\mathbb{R}}
\newcommand{\eps}{\varepsilon}
\newcommand{\Rea}{\operatorname{Re}}
\newcommand{\Ima}{\operatorname{Im}}
\newcommand{\dd}{\,\mathrm{d}}
\newcommand{\Cs}{\mathfrak C}

\title{Sharp stability estimates and recursive linearization for the one-dimensional multi-frequency inverse medium problem}
\author{Yanbo Wang\thanks{Independent researcher. \texttt{ybwang@fudan.edu.cn}}\quad Dan Liao\thanks{Lightupsoft Pty Ltd., Adelaide 5085, Australia. \texttt{liaodan@gmail.com}}}
\date{\today}

\begin{document}
\maketitle

\begin{abstract}
How far can one extend the frequency band in a single Gauss--Newton step? We consider one-sided impedance data for the one-dimensional Helmholtz equation. For a bounded class of $H^s$ media, $s>7/2$, with positive squared refractive index bounded away from zero and $C^1$ matching to the background, we obtain an $L^2$ stability estimate on $(0,K)$. The Lipschitz constant in the weighted data norm is independent of $K$. The error due to the finite band is bounded by $CK^{-s}$ times the $H^s$ distance between the media. The same estimate holds for the linearization. We also bound the nonlinear remainder by the $L^2$ distance raised to the power $\kappa=2-1/s$, uniformly in $K$. Both exponents are sharp on classes containing a relative neighborhood of the homogeneous medium. For a sufficiently accurate initial guess, these estimates allow the band edge to grow from $k_n$ to $k_{n+1}\le c k_n^\kappa$ with one constrained update per level after initialization. The reconstruction error at level $n$ is $O(\delta+k_n^{-s})$ for pointwise noise of size $\delta$.
\end{abstract}

\section{Introduction}\label{sec:intro}

Suppose that an approximate medium has been recovered from data on $(0,k)$. A larger band resolves finer features, but the current approximation must still be accurate enough for a linearized correction to be useful. How large can the next band be if we allow just one correction? This question arises in Chen's recursive linearization method \cite{Chen97}. Bao \cite{Bao22} suggested that a convergence analysis should account both for the stability of the inverse problem and for the resolution afforded by a finite band. See also the survey \cite{BLLT15}.

We study this question for the equation
\[
 \phi''+k^2(1+q)\phi=0
\]
on the line. The unknown $q$ is supported in $[0,1]$. We measure the impedance at the left endpoint for the solution outgoing to the right. Each step uses all the data up to the current band edge. We constrain the iterates to a fixed bounded set $Z$ in $H^s(0,1)$, $s>7/2$, on which $1+q$ is bounded away from zero and $q=q'=0$ at both endpoints.

Let $F_K$ denote the impedance on $(0,K)$ and equip the data space $Y_K$ with the weight $\min(1,k^{-2})$. For $q,q+h\in Z$ we prove
\begin{align*}
 \|h\|_{L^2}&\le C\|F_K(q+h)-F_K(q)\|_{Y_K}+CK^{-s}\|h\|_{H^s},\\
 \|F_K(q+h)-F_K(q)-DF_K(q)h\|_{Y_K}
 &\le C\|h\|_{H^1}\|h\|_{L^2}.
\end{align*}
The constants are independent of $K\ge1$. The first estimate holds for any pair of admissible media and also with $DF_K(q)h$ in place of the data difference. Interpolating in the second estimate gives the power $\kappa=2-1/s$ of $\|h\|_{L^2}$. We give examples at the homogeneous medium which show that neither $s$ in the finite-band term nor $\kappa$ in the remainder estimate can be increased.

The distinction between a high-frequency tail and a stability bound matters here. The pointwise asymptotics in Remark~\ref{rem:tail} suggest that the linearized impedance may decay as slowly as $k^{-1}$, owing to reflection at an endpoint where $q''$ jumps. Estimating the missing data by this decay alone gives a term of order $K^{-3/2}$. To recover the full power $K^{-s}$, we express the product of two Jost solutions in the mean travel-time coordinate. Its leading term gives an ordinary Fourier transform. The correction contributes at most $CK^{-1/2}\|h\|_{L^2}$ to the tail and can be absorbed. Only the leading term requires a derivative estimate. This argument also explains why higher order matching at the endpoints is unnecessary.

For the constrained iteration, let $\eps_n$ be the $L^2$ error after level $n$ and let $\delta$ bound the pointwise noise. Comparing the linearized least-squares objective at the new iterate and at the true medium gives
\[
 \eps_{n+1}\le a\eps_n^\kappa+C(\delta+k_{n+1}^{-s}).
\]
If $\eps_n$ is of order $k_n^{-s}$ above the noise floor, its contribution at the next step is of order $k_n^{-s\kappa}$. This is the origin of the growth rule $k_{n+1}\le c k_n^\kappa$. Theorem~\ref{thm:simple} gives the local hypotheses under which one update per level maintains the accuracy $O(\delta+k_n^{-s})$. Taking the largest permitted steps requires $O(\log\log k_N)$ levels after initialization. This count says nothing about the number of frequencies sampled within each band. The same recursion permits repeated updates on the final band, a comparison we pursue numerically in Section~\ref{sec:num}.

\paragraph{Related work.}
Bao, Liu and Wei \cite{BLW03} studied recursive linearization under derivative bounds and an $O(\Delta k)$ bound on changes in the solution between successive frequencies. Bao and Triki \cite{BT10} gave an abstract convergence analysis and discussed the null space of the linearization for a truncated scattering matrix. For sound-soft obstacles, Sini and Th\`anh \cite{ST12,ST15} related the accuracy of Newton updates to the smallest singular value on a space of observable shapes and to the variation of those shapes with frequency. Their estimates involve derivative bounds whose dependence on the band can be difficult to determine \cite[\S4.3]{ST15}. Here the stability and remainder estimates follow directly from the one-dimensional equation.

For the same one-dimensional inverse problem, Bao and Triki \cite{BT20} obtained Lipschitz stability in an $L^1$ data norm for the observable part defined by a truncated trace formula \cite{CR92,Chen92}. Our estimate concerns the medium itself and retains an explicit error for the unmeasured frequencies. Th\`anh and Klibanov \cite{TK19} took a different approach to initialization by constructing a globally strictly convex objective. Our convergence result is local, even though the stability estimate holds throughout $Z$.

Conditional stability also underlies the Landweber and multilevel projected descent methods of de Hoop, Qiu and Scherzer \cite{dHQS12,dHQS15}. For piecewise constant wave speeds, Beretta et al.~\cite{BdHFS16} quantified the dependence of stability on the number of subdomains. In our iteration the admissible set stays fixed as the data space grows. In two dimensions, Han, Liang and Zhao \cite{HLZ26} studied a truncated singular value method with a frequency-dependent remainder bound. Their observations on starting at high frequency are relevant to the comparison in Table~\ref{tab:direct}.

\paragraph{Formal verification.}
The theorems, propositions and corollaries of Sections~\ref{sec:frame}--\ref{sec:conv} have been formalized in the proof assistant Lean~4 with the library Mathlib \cite{LeanRepo}. The formalization starts from equation \eqref{eq:helm} and covers every $s>7/2$. It has no unproved steps and uses only the standard axioms of Lean and Mathlib. Theorems~\ref{thm:bandlower} and~\ref{thm:remlower} are formalized for balls centered at zero. The auxiliary lemmas and the results of Appendix~\ref{app:to} are proved there in the form needed for the theorems. The repository contains a table that matches each statement with its Lean counterpart and lists the differences in formulation. The remarks and the numerical experiments are not part of the formalization.

\section{Problem and algorithm}\label{sec:setting}

\subsection{Model and data}
Consider
\begin{equation}\label{eq:helm}
\phi''(x)+k^2\bigl(1+q(x)\bigr)\phi(x)=0,\qquad x\in\R,
\end{equation}
where $q$ is real-valued and supported in $[0,1]$. Write $\nu=\sqrt{1+q}$. For real $k\ne0$, let $\phi_+(\cdot,k)$ be the solution with $\phi_+(x,k)=e^{ikx}$ for $x\ge1$. Since $\Ima(\bar\phi_+\phi_+')$ is the constant $k\ne0$ (see the proof of Lemma~\ref{lem:basic}), $\phi_+(x,k)\ne0$ for all $x\in\R$, so we can define the impedance
\[
p(x,k)=\frac{\phi_+'(x,k)}{ik\,\phi_+(x,k)} .
\]
The data are $d(k)=p(0,k)$; they are related to the reflection coefficient $\mathcal R(k)$ for incidence from the left by $d=\frac{1-\mathcal R}{1+\mathcal R}$, and $d(-k)=\overline{d(k)}$. The impedance satisfies the Riccati equation
\begin{equation}\label{eq:riccati}
p'+ik\,p^2=ik\,(1+q),\qquad p(x,k)=1\quad(x\ge1).
\end{equation}

For $k_n>0$, let
\[
Y_n=L^2\bigl((0,k_n);\omega(k)\dd k\bigr),\qquad\omega(k)=\min(1,k^{-2}),
\]
regarded as a real Hilbert space with inner product $\Rea\int_0^{k_n}a\,\bar b\,\omega\dd k$. The forward map is $F_n(q)=d|_{(0,k_n)}\in Y_n$; when the band is irrelevant we write $F(q)=d$. The measured data $y$ satisfy
\begin{equation}\label{eq:noise}
|y(k)-F(q^\dagger)(k)|\le\delta\quad(0<k<k_N),\qquad\text{hence}\quad\eta_n:=\|y-F_n(q^\dagger)\|_{Y_n}\le\sqrt2\,\delta ,
\end{equation}
because $\int_0^\infty\omega=2$. The choice of the weight $\omega$ comes from Section~\ref{sec:ls}: what matters there is the $L^2$ norm of the linearized data on $[1,k_n]$ with weight $k^{-2}$; setting $\omega=1$ on $(0,1)$ only serves to make $\omega$ integrable, so that the $Y_n$ norms of the noise and of the second-order remainder have bounds independent of the frequency.

\subsection{Admissible class and constraint set}
Fix $s>7/2$ (Section~\ref{sec:imp} needs the media in $Z$ to belong to $C^3$), $\mu_0\in(0,1)$, a reference function $q_{\rm ref}$ and a radius $R_Z>0$, and let
\begin{equation}\label{eq:Z}
Z=\bigl\{q\in H^s(0,1):\ q(0)=q(1)=q'(0)=q'(1)=0,\ \|q-q_{\rm ref}\|_{H^s(0,1)}\le R_Z,\ 1+q\ge\mu_0\bigr\},
\end{equation}
with $q=0$ outside $[0,1]$. $Z$ is a bounded closed convex subset of $H^s(0,1)$. Write $M=\sup_{q,\tilde q\in Z}\|q-\tilde q\|_{H^s(0,1)}$, and assume $q^\dagger\in Z$.

The media in $Z$ match the background in $C^1$ at the endpoints, while $q''$ may jump there. By Sobolev embedding they belong to $C^3[0,1]$, and $\|q\|_{C^3[0,1]}$ is uniformly bounded on $Z$; write $\nu_{\max}:=\sup_{q\in Z}\max_{[0,1]}\sqrt{1+q}$. Below, $C$ and $c$ denote constants that depend only on $s,\mu_0,q_{\rm ref},R_Z$ and may change from one occurrence to the next.

\subsection{The constrained RLM}
By Lemma~\ref{lem:lin}, $F_n$ is Fr\'echet differentiable on $Z$ (along segments in $Z$), and the derivative $DF_n(q)\in\mathcal L(L^2(0,1),Y_n)$ has an explicit formula.

\begin{algorithm}\label{alg:rlm}
Given frequencies $1\le k_0<k_1<\dots<k_N$, an integer $J_0\ge1$, parameters $\alpha_n\ge0$ and an initial guess $q_{\rm init}\in Z$, define one \emph{update} at level $n$ by
\begin{equation}\label{eq:step}
\mathcal U_n(q_{\rm old})\in\operatorname*{argmin}_{q\in Z}\ \bigl\|DF_n(q_{\rm old})(q-q_{\rm old})+F_n(q_{\rm old})-y\bigr\|_{Y_n}^2+\alpha_n\|q-q_{\rm old}\|_{H^s(0,1)}^2 .
\end{equation}
Let $q_0$ be the result of $J_0$ updates at level $0$ starting from $q_{\rm init}$, and then $q_n=\mathcal U_n(q_{n-1})$, $n=1,\dots,N$. Write $\eps_n=\|q_n-q^\dagger\|_{L^2(0,1)}$.
\end{algorithm}

The objective in \eqref{eq:step} is convex and weakly lower semicontinuous on $H^s(0,1)$ and $Z$ is weakly compact, so a minimizer exists; it is unique when $\alpha_n>0$. If the constraint $q\in Z$ is dropped and $\alpha_n>0$, \eqref{eq:step} is the Tikhonov-regularized Gauss--Newton step of \cite[(5.3)]{BT10}. We shall see that $\alpha_n=0$ is also allowed: the regularization can be provided entirely by the constraint.

\begin{remark}[relation to the standard RLM]\label{rem:standard}
Each step at level $n$ uses the whole interval $(0,k_n)$. The initial guess is assumed to lie in a fixed $L^2$ neighborhood of the truth. We do not analyze a Born initialization of the kind used in \cite{Chen97,BLLT15}. The constraint on $q$ supplies the smoothness bound even when $\alpha_n=0$.
\end{remark}

\section{The convergence framework}\label{sec:frame}

The comparison with the true medium uses only convexity of the constraint and two estimates for the forward map. We give the argument for a single band.

Let $Z\subset H^s(0,1)$ be closed, convex and bounded in $H^s$, with $M=\sup_{v,\tilde v\in Z}\|v-\tilde v\|_{H^s}$; let $Y$ be a real Hilbert space and $F:Z\to Y$ Fr\'echet differentiable along segments; let $z\in Z$ and $\|y-F(z)\|_Y\le\eta$. Assume that there are constants $\Cs,\beta,A$ and $\kappa>1$ such that
\begin{enumerate}[label=(A\arabic*),leftmargin=2.5em]
\item $\|h\|_{L^2}\le\Cs\|DF(v)h\|_Y+\beta\|h\|_{H^s}$ for $v\in Z$, $h\in Z-Z$;
\item $\|F(\tilde v)-F(v)-DF(v)(\tilde v-v)\|_Y\le A\|\tilde v-v\|_{L^2}^\kappa$ for $v,\tilde v\in Z$.
\end{enumerate}
For $v\in Z$ and $\alpha\ge0$, let $v^+$ denote a minimizer of the problem obtained from \eqref{eq:step} by replacing $F_n,\alpha_n,q_{\rm old}$ with $F,\alpha,v$; a minimizer exists when $Z$ is weakly compact and $DF(v)$ is bounded.

\begin{lemma}\label{lem:step}
If $0\le\alpha\le(\beta/\Cs)^2$, then for $v\in Z$ and any minimizer $v^+$,
\[
\|v^+-z\|_{L^2}\le a\,\|v-z\|_{L^2}^\kappa+b,\qquad a=2\Cs A,\quad b=2\Cs\eta+2\beta M .
\]
\end{lemma}

\begin{proof}
Let $\mathcal N=F(v)-F(z)-DF(v)(v-z)$ and $\xi=y-F(z)$. Then $F(v)-y=DF(v)(v-z)+\mathcal N-\xi$, and by (A2), $\|\mathcal N\|\le A\|v-z\|^\kappa$. The point $z\in Z$ is feasible for \eqref{eq:step}; the value of the objective at $z$ is $\|\mathcal N-\xi\|^2+\alpha\|z-v\|_{H^s}^2$, and at $v^+$ it is $\|DF(v)(v^+-z)+\mathcal N-\xi\|^2+\alpha\|v^+-v\|_{H^s}^2$. By minimality,
\[
\|DF(v)(v^+-z)\|\le2(\|\mathcal N\|+\eta)+\sqrt\alpha\,M .
\]
Since $v^+-z\in Z-Z$, (A1) gives
\[
\|v^+-z\|\le\Cs\bigl(2\|\mathcal N\|+2\eta+\sqrt\alpha M\bigr)+\beta M\le2\Cs A\|v-z\|^\kappa+2\Cs\eta+2\beta M .
\]
\end{proof}

This argument needs neither a convergence radius nor smallness of the update. At the starting level the same update is applied several times, for which we need the following simple fact.

\begin{lemma}\label{lem:same}
Let $a>0$, $b\ge0$ and $\kappa>1$, and let $(\eps_j)$ be a nonnegative sequence with $\eps_{j+1}\le a\eps_j^\kappa+b$ for $j\ge0$. Let $r=(4a)^{-1/(\kappa-1)}$. If $\eps_0\le r$ and $b\le\frac34r$, then $\eps_j\le r$ and $\eps_j\le4^{-j}\eps_0+\frac43b$ for all $j$.
\end{lemma}

\begin{proof}
If $\eps_j\le r$, then $a\eps_j^{\kappa-1}\le\frac14$, hence $\eps_{j+1}\le\frac14\eps_j+b\le r$. Iterating $\eps_{j+1}\le\frac14\eps_j+b$ gives the second claim.
\end{proof}

For the impedance data, $\eta_n\le\sqrt2\,\delta$. The issue is to keep $\Cs$ and $A$ bounded as the band grows while making $\beta$ small.

\section{Uniform estimates for the impedance}\label{sec:imp}

\subsection{Flux and energy}
\begin{lemma}\label{lem:basic}
There exists $C_0\ge1$ such that for $q\in Z$, real $k\ne0$ and $x\in[0,1]$,
\[
C_0^{-1}\le|\phi_+(x,k)|\le C_0,\qquad|\phi_+'(x,k)|\le C_0|k| .
\]
Consequently there exist $p^*,p_*,c_1>0$ such that $|p|\le p^*$, $\Rea p=|\phi_+|^{-2}\ge p_*$, and
\[\Bigl|\exp\Bigl(2ik\int_t^xp\Bigr)\Bigr|\le c_1\qquad\text{for all }t,x\in[0,1].\]
\end{lemma}

\begin{proof}
By \eqref{eq:helm}, $(\bar\phi\phi')'=|\phi'|^2-k^2\nu^2|\phi|^2$ is real, so $\Ima(\bar\phi_+\phi_+')$ is constant, equal to $k$ for $x\ge1$. Let $\mathcal W=|\phi'|^2+k^2\nu^2|\phi|^2$. Then $\mathcal W'=2k^2\nu\nu'|\phi|^2$, hence $|\mathcal W'|\le2(|\nu'|/\nu)\mathcal W$ and
\[
\mathcal W(x)\le\mathcal W(1)\exp\Bigl(2\int_0^1\frac{|\nu'|}\nu\Bigr)=2k^2\exp\Bigl(2\int_0^1\frac{|\nu'|}\nu\Bigr),
\]
which gives the upper bounds. The lower bound follows from $|k|=|\Ima\bar\phi_+\phi_+'|\le|\phi_+||\phi_+'|$. Next, $\Rea p=\Ima(\bar\phi_+\phi_+')/(k|\phi_+|^2)=|\phi_+|^{-2}$. Finally, $ik\,p=(\log\phi_+)'$ gives $\exp(2ik\int_t^xp)=(\phi_+(x)/\phi_+(t))^2$. The quantity $\int_0^1|\nu'|/\nu$ is uniformly bounded on $Z$.
\end{proof}

\subsection{Liouville transform and Jost function}
Let $\tau(x)=\int_0^x\nu$, $T_1=\tau(1)$ and $\phi=\nu^{-1/2}\psi(\tau)$. Then \eqref{eq:helm} becomes
\begin{equation}\label{eq:schr}
\psi_{\tau\tau}+k^2\psi=V\psi,\qquad V=-\frac{(\nu^{-1/2})''}{\nu^{-1/2}\,\nu^2},
\end{equation}
where primes denote derivatives with respect to $x$. For $q\in Z$ we have $\nu\in C^3[0,1]$, so $V$ belongs to $C^1$ on $[0,T_1]$ (with one-sided derivatives at the endpoints) and vanishes outside $[0,T_1]$; since $q=q'=0$ at the endpoints while $q''$ need not vanish, $V$ may jump at $\tau=0,T_1$, for instance $V(0^+)=q''(0)/4$. $\|V\|_{W^{1,\infty}(0,T_1)}$ and $T_1$ are uniformly bounded on $Z$. Let $\psi$ be the solution of \eqref{eq:schr} with $\psi=e^{ik\tau}$ for $\tau\ge T_1$; then $\phi_+=e^{ik(1-T_1)}\nu^{-1/2}\psi$. The function $m(\tau,k)=e^{-ik\tau}\psi(\tau,k)$ satisfies the Volterra equation
\begin{equation}\label{eq:jost}
m(\tau)=1+\int_\tau^{T_1}\frac{e^{2ik(\sigma-\tau)}-1}{2ik}\,V(\sigma)m(\sigma)\dd\sigma .
\end{equation}

\begin{lemma}\label{lem:jost}
There exist $C$ and $k_*\ge1$ such that for $q\in Z$, $|k|\ge1$ and $\tau\in[0,T_1]$,
\[
|m-1|\le\frac C{|k|},\quad|\partial_\tau m|\le\frac C{|k|},\quad|\partial_\tau^2m|\le C,\quad|\partial_\tau^3m|\le C|k| ,
\]
with one-sided derivatives at the endpoints. Moreover $|m|\ge\frac12$ when $|k|\ge k_*$.
\end{lemma}

\begin{proof}
The kernel in \eqref{eq:jost} has modulus at most $1/|k|$, so Gronwall's inequality gives $|m|\le C$ and $|m-1|\le C/|k|$. Differentiating \eqref{eq:jost},
\[
\partial_\tau m=-\int_\tau^{T_1}e^{2ik(\sigma-\tau)}Vm\dd\sigma .
\]
The integral first gives $\|\partial_\tau m\|_\infty\le\|V\|_{L^1}\|m\|_\infty\le C$. Thus $Vm$ is uniformly bounded in $W^{1,\infty}(0,T_1)$. Integrating by parts once gives
\begin{equation}\label{eq:mtau}
2ik\,\partial_\tau m=V(\tau)m(\tau)-V(T_1^-)e^{2ik(T_1-\tau)}+\int_\tau^{T_1}e^{2ik(\sigma-\tau)}(Vm)'(\sigma)\dd\sigma ,
\end{equation}
so $\partial_\tau m=O(1/k)$. Differentiating once more, $\partial_\tau^2m=Vm+2ik\int_\tau^{T_1}e^{2ik(\sigma-\tau)}Vm=Vm-2ik\,\partial_\tau m$, and inserting \eqref{eq:mtau},
\[
\partial_\tau^2m=V(T_1^-)e^{2ik(T_1-\tau)}-\int_\tau^{T_1}e^{2ik(\sigma-\tau)}(Vm)'\dd\sigma=O(1).
\]
Differentiating this identity gives $\partial_\tau^3m=O(k)$.
\end{proof}

\subsection{Bounds for derivatives of the impedance}
\begin{lemma}\label{lem:H}
There exists $C$ such that $|\partial_x^jp(x,k)|\le C$ for $q\in Z$, $|k|\ge1$, $x\in[0,1]$ and $j=0,1,2$.
\end{lemma}

\begin{proof}
For $|k|\ge k_*$, the representation $\phi_+=e^{ik(1-T_1)}\nu^{-1/2}e^{ik\tau}m$ gives
\begin{equation}\label{eq:pjost}
p=\nu+\frac1{ik}\Bigl(\frac{\nu\,\partial_\tau m}{m}-\frac{\nu'}{2\nu}\Bigr).
\end{equation}
Using $\partial_x=\nu\partial_\tau$, $\partial_x^jp$ is a polynomial in the derivatives of $\nu$ up to order $j+1$, in $\partial_\tau^im$ ($i\le j+1$) and in $1/m$ and $1/\nu$, where every term containing $m$ carries a factor $1/k$. By Lemma~\ref{lem:jost} and the uniform $C^3$ bound on $\nu\ge\sqrt{\mu_0}$, this is bounded for $j\le2$. For $1\le|k|\le k_*$, \eqref{eq:riccati} gives $p'=-ik(p^2-\nu^2)$ and $p''=-ik(2pp'-q')$, and we use Lemma~\ref{lem:basic}.
\end{proof}

\begin{remark}\label{rem:ell}
Lemma~\ref{lem:H} uses the $C^1$ matching of the medium at the endpoints: then $V$ is bounded and the boundary term at $T_1$ in \eqref{eq:mtau} carries a factor $1/k$. If the medium is merely continuous at the endpoints (with a corner), $V$ contains a Dirac measure there; then $\partial_\tau m=O(1)$, $\partial_\tau^2m=O(k)$, $\partial_\tau^3m=O(k^2)$, hence $p'=O(1)$ but $p''=O(k)$. In Section~\ref{sec:num-rem} (Figure~\ref{fig:rem}) we observe that the second-order remainder then grows roughly like $k$.
\end{remark}

\subsection{Linearization and an exact formula for the second-order remainder}
\begin{lemma}\label{lem:Rexact}
Let $q,\ q+h\in Z$ and let $k$ be a nonzero real number. Let $\tilde p$ be the impedance of $q+h$, $u=\tilde p-p$, $P=\tilde p+p$, $\mathcal E(t)=\exp(2ik\int_0^tp)$, and let $w$ be the solution of
\[
w'+2ikp\,w=ikh,\qquad w(1)=0 .
\]
Then:
\begin{enumerate}[label=(\alph*),leftmargin=2em]
\item $w(0)=-ik\int_0^1h\,\mathcal E\dd t$, and $\mathcal E(t)=(\phi_+(t,k)/\phi_+(0,k))^2$;
\item $u'+ikPu=ikh$, $u(1)=0$; with $\Phi(x,t)=\exp(ik\int_x^tP)$ we have $u(x)=-ik\int_x^1h(t)\Phi(x,t)\dd t$, $|\Phi|\le c_1$, and $|u(x)|\le c_1|k|\,\|h\|_{L^1}$;
\item $\displaystyle F(q+h)(k)-F(q)(k)-w(0)=ik\int_0^1u(t)^2\,\mathcal E(t)\dd t$.
\end{enumerate}
\end{lemma}

\begin{proof}
(a) $(\mathcal Ew)'=ikh\mathcal E$; integrate over $(0,1)$. The representation of $\mathcal E$ is in the proof of Lemma~\ref{lem:basic}. (b) Subtracting the two Riccati equations \eqref{eq:riccati} gives the equation, and integrating it gives the representation of $u$; by Lemma~\ref{lem:basic} (applied to $q$ and to $q+h$),
\begin{equation}\label{eq:Phi}
|\Phi(x,t)|\le\Bigl|e^{2ik\int_x^tp}\Bigr|^{1/2}\Bigl|e^{2ik\int_x^t\tilde p}\Bigr|^{1/2}\le c_1 .
\end{equation}
(c) Since $Pu=2pu+u^2$, we have $u'+2ikpu=ikh-iku^2$, so $\rho=u-w$ satisfies $\rho'+2ikp\,\rho=-iku^2$, $\rho(1)=0$. Hence $(\mathcal E\rho)'=-iku^2\mathcal E$, and integration gives $\rho(0)=ik\int_0^1u^2\mathcal E$. Finally $\rho(0)=\tilde p(0)-p(0)-w(0)$.
\end{proof}

\begin{lemma}\label{lem:lin}
For $q\in Z$, $F_n$ is Fr\'echet differentiable along segments in $Z$, and for $h\in L^2(0,1)$,
\[
DF(q)h\,(k)=-ik\int_0^1h(t)\Bigl(\frac{\phi_+(t,k)}{\phi_+(0,k)}\Bigr)^2\dd t
=-ik\int_0^1h(t)\exp\Bigl(2ik\int_0^tp(\sigma,k)\dd\sigma\Bigr)\dd t .
\]
\end{lemma}

\begin{proof}
By Lemma~\ref{lem:Rexact}(a), the right-hand side is linear in $h$ and has modulus at most $c_1|k|\|h\|_{L^1}$, so $h\mapsto w(0)|_{(0,k_n)}$ is a bounded linear operator $L^2(0,1)\to Y_n$. For $q,\ q+h\in Z$, Lemma~\ref{lem:Rexact}(b)(c) gives $|F(q+h)(k)-F(q)(k)-w(0)|\le c_1^3|k|^3\|h\|_{L^1}^2$, so the $Y_n$ norm of this difference is at most $Ck_n^{5/2}\|h\|_{L^2}^2$.
\end{proof}

\section{Linearized stability}\label{sec:ls}

We first estimate the missing frequencies by integrating twice in space. This gives an explicit stability constant and a defect measured in $C^2$. Section~\ref{sec:sharp} uses the same Fourier representation to obtain the sharper Sobolev estimate.

\begin{theorem}\label{thm:ls}
There exist $\Cs$ and $C$ such that for $q\in Z$, $k_n\ge1$ and real-valued $h\in C^2[0,1]$ with $h(0)=h(1)=h'(0)=h'(1)=0$,
\[
\|h\|_{L^2(0,1)}\le\Cs\,\|DF_n(q)h\|_{Y_n}+C\,k_n^{-3/2}\|h\|_{C^2[0,1]} .
\]
For $h\in Z-Z$, Sobolev embedding bounds the last term by $C k_n^{-3/2}\|h\|_{H^s}$.
\end{theorem}

The constant $\Cs$ is independent of $k_n$. The defect $\beta_n\|h\|_{H^s}$ reflects the finiteness of the band: data on $(0,k_n)$ can only determine the resolvable part of $h$, and the rest is controlled by the smoothness of $h$. The defect term cannot be removed: $DF_n(q)$ is a Hilbert--Schmidt operator $L^2(0,1)\to Y_n$, so $\|h\|_{L^2}\le C\|DF_n(q)h\|_{Y_n}$ cannot hold on an infinite-dimensional space (see Table~\ref{tab:ls} for numerical values). The proof has three steps: transformation operators are used to write the linearized data exactly as a Fourier transform (Lemma~\ref{lem:fourier}); time--frequency concentration controls the low frequencies (Lemma~\ref{lem:conc}); and integration by parts controls the tail above $k_n$ (Lemma~\ref{lem:tail}).

\subsection{Fourier representation of the linearized data}
\begin{lemma}\label{lem:sq}
There exist $\Lambda$, depending only on $\|V\|_{L^1}$ and $T_1$, and a real-valued measurable function $L(\tau,\vartheta)$ ($0\le\tau\le\vartheta\le2T_1$) with $|L|\le\Lambda$, such that for all real $k$,
\begin{equation}\label{eq:sq}
\psi(\tau,k)^2=e^{2ik\tau}+\int_\tau^{2T_1}L(\tau,\vartheta)e^{2ik\vartheta}\dd\vartheta ,\qquad\tau\in[0,T_1].
\end{equation}
Moreover $|\psi(0,k)|=|\phi_+(0,k)|\in[C_0^{-1},C_0]$, and $\bar\Lambda:=\sup_{q\in Z}\Lambda<\infty$.
\end{lemma}

\begin{proof}
For \eqref{eq:sq} see Appendix~\ref{app:to} (Corollary~\ref{cor:sq}). Since $\nu(0)=1$, $|\psi(0,k)|=|\phi_+(0,k)|$; then use Lemma~\ref{lem:basic}.
\end{proof}

\begin{lemma}\label{lem:fourier}
For $h\in L^2(0,1)$, let $g(\tau)=h(x)/\nu(x)^2$ (with $\tau=\tau(x)$, and $g=0$ on $(T_1,2T_1)$) and $G=(I+\mathcal K)g$, where $(\mathcal Kg)(\vartheta)=\int_0^{\min(\vartheta,T_1)}g(\tau)L(\tau,\vartheta)\dd\tau$, $\vartheta\in(0,2T_1)$. Then for real $k\ne0$,
\[
\widehat G(k):=\int_0^{2T_1}G(\vartheta)e^{2ik\vartheta}\dd\vartheta=\frac{i\,\psi(0,k)^2}{k}\,DF(q)h\,(k).
\]
Moreover $\|(I+\mathcal K)^{-1}\|_{L^2(0,2T_1)\to L^2(0,2T_1)}\le e^{2T_1\Lambda}$.
\end{lemma}

\begin{proof}
By Lemma~\ref{lem:lin}, $\phi_+=e^{ik(1-T_1)}\nu^{-1/2}\psi$ and $\nu(0)=1$,
\[
DF(q)h\,(k)=-\frac{ik}{\psi(0,k)^2}\int_0^1h(t)\frac{\psi(\tau(t),k)^2}{\nu(t)}\dd t=-\frac{ik}{\psi(0,k)^2}\int_0^{T_1}g(\tau)\psi(\tau,k)^2\dd\tau ,
\]
where we used $\dd t=\dd\tau/\nu$. Inserting \eqref{eq:sq} and interchanging the order of integration gives the first claim. $\mathcal K$ is an operator of Volterra type, and the kernel of $\mathcal K^j$ is at most $\Lambda^j(\vartheta-\tau)^{j-1}/(j-1)!$; by Schur's test, $\|\mathcal K^j\|\le(2T_1\Lambda)^j/j!$, and summing the Neumann series gives the second claim.
\end{proof}

\subsection{Time--frequency concentration}
\begin{lemma}\label{lem:conc}
For $T>0$, let
\[
\lambda_0(T)=\sup_{0\ne G\in L^2(0,T)}\frac{\int_{-1}^{1}|\widehat G(k)|^2\dd k}{\int_\R|\widehat G(k)|^2\dd k} .
\]
Then $\int_\R|\widehat G|^2\dd k=\pi\|G\|_{L^2(0,T)}^2$, $\lambda_0(T)<1$, and $\lambda_0$ is nondecreasing in $T$.
\end{lemma}

\begin{proof}
The identity is Plancherel's theorem (the frequency variable in $\widehat G$ is $2k$). The map $G\mapsto\mathbf 1_{(-1,1)}\widehat G$ is a Hilbert--Schmidt operator $L^2(0,T)\to L^2(\R)$, so the supremum is attained. If $\lambda_0(T)=1$, there is $G\ne0$ such that $\widehat G$ vanishes for $|k|\ge1$; but $\widehat G$ is entire, hence $\widehat G\equiv0$, a contradiction. Monotonicity follows from $L^2(0,T)\subset L^2(0,T')$ for $T<T'$.
\end{proof}

$\lambda_0(T)$ is the largest concentration eigenvalue of the prolate spheroidal wave functions, corresponding to the Slepian parameter $c=T$ (see \cite[\S III, eq.~(8) and \S IV, eq.~(22)]{SP61} and \cite{LP61}). For the media of Section~\ref{sec:num}, $T_1\approx1.20,1.64,2.08$ for $Q=1,4,8$, and numerically $\lambda_0(2T_1)\approx0.935,0.985,0.997$. On $Z$ we have $T_1\le\nu_{\max}$; below we write $\bar\lambda_0=\lambda_0(2\nu_{\max})<1$.

\subsection{The high-frequency tail}
\begin{lemma}\label{lem:tail}
There exists $C$ such that $|DF(q)h\,(k)|\le C|k|^{-1}\|h\|_{C^2}$ for $q\in Z$, $|k|\ge1$ and $h\in C^2[0,1]$ with $h(0)=h(1)=h'(0)=h'(1)=0$.
\end{lemma}

\begin{proof}
Let $\mathcal E=\exp(2ik\int_0^tp)$, so that $\mathcal E'=2ikp\,\mathcal E$. Since $h(0)=h(1)=0$, $\int_0^1h\mathcal E=-\frac1{2ik}\int_0^1\varsigma\mathcal E$ with $\varsigma=(h/p)'$. Since $h'(0)=h'(1)=0$, $\varsigma$ vanishes at the endpoints, and one more integration by parts gives $\int_0^1\varsigma\mathcal E=-\frac1{2ik}\int_0^1(\varsigma/p)'\mathcal E$. By Lemmas~\ref{lem:basic} and~\ref{lem:H}, $|(\varsigma/p)'|\le C\|h\|_{C^2}$, hence $|\int h\mathcal E|\le Ck^{-2}\|h\|_{C^2}$, and the claim follows from Lemma~\ref{lem:lin}.
\end{proof}

\begin{remark}\label{rem:tail}
Formal expansions and numerical computations both indicate that the order $k^{-1}$ in Lemma~\ref{lem:tail} cannot be improved in general, so that the defect order $k_n^{-3/2}$ is the best that this line of proof can give. The reason is the jump $V(T_1^-)=q''(1)/4$ of $V$ at $\tau=T_1$: it produces an $O(1)$ component of $p''$ that no longer oscillates after multiplication by $\mathcal E$. A formal expansion based on Lemma~\ref{lem:jost} and \eqref{eq:pjost} gives, for $h\in C^2[0,1]$ with $h(0)=h(1)=h'(0)=h'(1)=0$,
\[
k\,|DF(q)h\,(k)|=\frac{|q''(1)|}{8}\Bigl|\int_0^1\frac h\nu\Bigr|+o(1),\qquad k\to\infty .
\]
Numerically, for the medium with $Q=1$ and $h=(4x(1-x))^6$, the leading term on the right is $1.137$, while $k|DF(q)h(k)|$ varies from $1.19$ to $1.14$ for $k$ between $25$ and $400$. The contribution displayed above depends on $h$ only through $\int h/\nu$. Section~\ref{sec:sharp} controls it together with the other Jost corrections.
\end{remark}

\subsection{Proof of Theorem~\ref{thm:ls}}
$L$ is real-valued, so $G$ is real-valued and $\widehat G(-k)=\overline{\widehat G(k)}$. By Lemma~\ref{lem:conc} (with $T=2T_1$ and $\lambda_0(2T_1)\le\bar\lambda_0$) and Lemmas~\ref{lem:fourier} and~\ref{lem:sq},
\[
(1-\bar\lambda_0)\pi\|G\|^2\le2\int_1^\infty|\widehat G|^2\dd k\le2C_0^4\int_1^\infty\frac{|DF(q)h|^2}{k^2}\dd k .
\]
On $[1,k_n]$ we have $k^{-2}=\omega(k)$, and this part is at most $\|DF_n(q)h\|_{Y_n}^2$; on $[k_n,\infty)$ we use Lemma~\ref{lem:tail}, and this part is at most $Ck_n^{-3}\|h\|_{C^2}^2$. Finally, $\|h\|_{L^2(0,1)}^2=\int_0^{T_1}\nu^3g^2\dd\tau\le\nu_{\max}^3\|g\|^2$ and $\|g\|\le e^{2\nu_{\max}\bar\Lambda}\|G\|$. This proves the theorem, with
\[
\Cs=\nu_{\max}^{3/2}\,e^{2\nu_{\max}\bar\Lambda}\,C_0^2\,\sqrt{\frac{2}{(1-\bar\lambda_0)\pi}} .
\]
The second claim follows from $\|h\|_{C^2}\le C\|h\|_{H^s}$. \qed

\begin{remark}\label{rem:ls}
This constant is very conservative, mainly because of the factors $e^{2\nu_{\max}\bar\Lambda}$ and $C_0^2$. Among the other factors, even if $\bar\lambda_0$ is replaced by the value $\lambda_0(2T_1)\approx0.935$ for $Q=1$, the factor $\sqrt{2/((1-\bar\lambda_0)\pi)}$ is about $3.1$, and the remaining factors are at least $1$; in contrast, the stability constants of the discretized problem in Section~\ref{sec:num} (within the range of resolvable modes) are about $1.2$ to $2.75$.
\end{remark}

\subsection{Stability for differences of the forward map}\label{sec:global}
Lemma~\ref{lem:Rexact}(b) replaces the square of one Jost solution by the product of two. The phase is then the sum of the two travel times, which is strictly increasing even when the media are far apart.

\begin{theorem}\label{thm:global}
There exist $\Cs'$ and $C$ such that for all $q,\tilde q\in Z$ and $k_n\ge1$,
\[
\|\tilde q-q\|_{L^2(0,1)}\le\Cs'\,\|F_n(\tilde q)-F_n(q)\|_{Y_n}+C\,k_n^{-3/2}\|\tilde q-q\|_{C^2[0,1]} .
\]
\end{theorem}

\begin{proof}
Let $h=\tilde q-q$ and use the notation of Lemma~\ref{lem:Rexact}. Quantities with a tilde refer to $\tilde q$: $\tilde\nu=\sqrt{1+\tilde q}$, $\tilde\tau(x)=\int_0^x\tilde\nu$, $\tilde T_1=\tilde\tau(1)$, and $\tilde\psi,\tilde K,\tilde\phi_+$ are the objects of Section~\ref{sec:imp} and Proposition~\ref{prop:to} for $\tilde q$. Then $F(\tilde q)-F(q)=u(0)$ and, by Lemma~\ref{lem:Rexact}(b), $ik\,p=(\log\phi_+)'$ and $ik\,\tilde p=(\log\tilde\phi_+)'$,
\[
u(0,k)=-ik\int_0^1h(t)\,\frac{\phi_+(t)\tilde\phi_+(t)}{\phi_+(0)\tilde\phi_+(0)}\dd t
=-\frac{ik}{\psi(0,k)\tilde\psi(0,k)}\int_0^1\frac{h(t)}{(\nu\tilde\nu)^{1/2}(t)}\,\psi(\tau(t),k)\,\tilde\psi(\tilde\tau(t),k)\dd t ,
\]
since $\phi_+=e^{ik(1-T_1)}\nu^{-1/2}\psi(\tau(\cdot),k)$ and $\nu(0)=\tilde\nu(0)=1$.

\emph{Step 1: Fourier representation.} Let $\bar\tau(t)=\frac12(\tau(t)+\tilde\tau(t))$ and $S_1=\bar\tau(1)=\frac12(T_1+\tilde T_1)\le\nu_{\max}$; then $\dd\bar\tau=\frac12(\nu+\tilde\nu)\dd t$. By Proposition~\ref{prop:to} applied to both media, as in the proof of Lemma~\ref{lem:planch},
\[
\begin{aligned}\psi(\tau,k)\tilde\psi(\tilde\tau,k)&=e^{ik(\tau+\tilde\tau)}+e^{ik\tau}\!\int\!\tilde K(\tilde\tau,\sigma)e^{ik\sigma}\dd\sigma\\&\quad+e^{ik\tilde\tau}\!\int\!K(\tau,\sigma)e^{ik\sigma}\dd\sigma+\int\!\!\!\int K(\tau,\sigma)\tilde K(\tilde\tau,\sigma')e^{ik(\sigma+\sigma')}\dd\sigma\dd\sigma' .\end{aligned}
\]
In the last three terms the exponents are $2ik\vartheta$ with $2\vartheta=\tau+\sigma$ ($\sigma\ge\tilde\tau$), $2\vartheta=\tilde\tau+\sigma$ ($\sigma\ge\tau$) and $2\vartheta=\sigma+\sigma'$, so that $\vartheta\ge\bar\tau$ in each of them; by the support property of $K$ and $\tilde K$, $\vartheta\le2S_1$. Hence there is a real-valued function $L_2(\bar\tau,\vartheta)$ ($0\le\bar\tau\le\vartheta\le2S_1$), with $|L_2|\le\Lambda_2:=4\Theta+4\nu_{\max}\Theta^2$, $\Theta=\sup_{q\in Z}\Theta_V$, such that
\[
\psi(\tau(t),k)\,\tilde\psi(\tilde\tau(t),k)=e^{2ik\bar\tau(t)}+\int_{\bar\tau(t)}^{2S_1}L_2(\bar\tau(t),\vartheta)e^{2ik\vartheta}\dd\vartheta .
\]
This is \eqref{eq:sq} with $\tau$ replaced by the mean travel time $\bar\tau$. Let $g(\bar\tau)=h(t)\big/\bigl((\nu\tilde\nu)^{1/2}\,\frac12(\nu+\tilde\nu)\bigr)(t)$ with $\bar\tau=\bar\tau(t)$, $g=0$ on $(S_1,2S_1)$, and $G=(I+\mathcal K_2)g$, $(\mathcal K_2g)(\vartheta)=\int_0^{\min(\vartheta,S_1)}g(\bar\tau)L_2(\bar\tau,\vartheta)\dd\bar\tau$. Exactly as in Lemma~\ref{lem:fourier},
\[
\widehat G(k)=\int_0^{2S_1}G(\vartheta)e^{2ik\vartheta}\dd\vartheta=\frac{i\,\psi(0,k)\tilde\psi(0,k)}{k}\,u(0,k),\qquad\|(I+\mathcal K_2)^{-1}\|\le e^{2\nu_{\max}\Lambda_2}.
\]

\emph{Step 2: concentration.} $G$ is real-valued and supported in $[0,2S_1]\subset[0,2\nu_{\max}]$, and the bound at zero is uniform, $|\psi(0,k)\tilde\psi(0,k)|\le C_0^2$. Lemma~\ref{lem:conc} now gives
\[
(1-\bar\lambda_0)\pi\|G\|^2\le2\int_1^\infty|\widehat G|^2\dd k\le2C_0^4\int_1^\infty\frac{|u(0,k)|^2}{k^2}\dd k .
\]

\emph{Step 3: tail.} Let $|k|\ge1$. Since $\partial_t\Phi(0,t)=ikP\Phi(0,t)$ and $h(0)=h(1)=0$, an integration by parts gives $u(0)=\int_0^1\chi_1\Phi(0,t)\dd t$ with $\chi_1=(h/P)'$. Since $h=h'=0$ at both endpoints (both media satisfy the endpoint conditions in \eqref{eq:Z}), $\chi_1(0)=\chi_1(1)=0$, and one more integration by parts with $\partial_t\Phi=ikP\Phi$ gives $u(0)=-\frac1{ik}\int_0^1(\chi_1/P)'\Phi(0,t)\dd t$. By Lemmas~\ref{lem:basic} and~\ref{lem:H} applied to both media, $\Rea P\ge2p_*$ and $|P'|,|P''|\le C$, hence $|u(0,k)|\le C|k|^{-1}\|h\|_{C^2}$. So the part of the integral in Step~2 over $[k_n,\infty)$ is at most $Ck_n^{-3}\|h\|_{C^2}^2$, and the part over $[1,k_n]$ is at most $\|F_n(\tilde q)-F_n(q)\|_{Y_n}^2$.

\emph{Step 4.} $\|h\|_{L^2(0,1)}^2=\int_0^{S_1}g^2\,\nu\tilde\nu\,\tfrac12(\nu+\tilde\nu)\dd\bar\tau\le\nu_{\max}^3\|g\|^2$ and $\|g\|\le e^{2\nu_{\max}\Lambda_2}\|G\|$. This proves the theorem with $\Cs'=\nu_{\max}^{3/2}e^{2\nu_{\max}\Lambda_2}C_0^2\sqrt{2/((1-\bar\lambda_0)\pi)}$.
\end{proof}

Theorem~\ref{thm:ls} is the formal linearization of this proof: replacing $u(0)$ by $DF(q)h$ and $\tilde\psi(\tilde\tau)$ by $\psi(\tau)$ gives $\bar\tau\to\tau$, $L_2\to L$ and $\Lambda_2\to\bar\Lambda\le\Lambda_2$.

\section{The second-order remainder}\label{sec:rem}

For $q,q+h\in Z$, put
\[
R(k)=F(q+h)(k)-F(q)(k)-DF(q)h\,(k).
\]
The direct bound $|R(k)|\le c_1^3|k|^3\|h\|_{L^1}^2$ loses three powers of frequency. We use the oscillation in the product of the two outgoing solutions to estimate $R$ over the whole band.

\subsection{A Plancherel estimate for two media}
\begin{lemma}\label{lem:planch}
There exists $C$ such that for $q,\ q+h\in Z$, $g\in L^2(0,1)$ and $t\in[0,1]$,
\[
\int_\R\Bigl|\int_t^1g(s)\Phi(t,s,k)\dd s\Bigr|^2\dd k\le C\|g\|_{L^2(0,1)}^2 .
\]
In particular (taking $h=0$, $t=0$), $\|DF(q)g\|_{Y_n}\le C\|g\|_{L^2}$ for all $k_n>0$; moreover $\|u(0,\cdot)\|_{Y_n}\le C\|h\|_{L^2}$ and $\sup_{t}\int_0^\infty\omega(k)|u(t,k)|^2\dd k\le C\|h\|_{L^2}^2$.
\end{lemma}

\begin{proof}
Since $ik\,p=(\log\phi_+)'$, we have $\Phi(t,s)=\phi_+(s)\tilde\phi_+(s)/(\phi_+(t)\tilde\phi_+(t))$, where $\tilde\phi_+$ is the Jost solution of $q+h$. By Lemma~\ref{lem:basic}, $|\phi_+(t)\tilde\phi_+(t)|^{-1}\le C_0^2$. Moreover $\phi_+=e^{ik(1-T_1)}\nu^{-1/2}\psi(\tau(\cdot),k)$, and similarly for $\tilde\phi_+$, so it suffices to estimate
\[
J(k)=\int_t^1g(s)W_0(s)\,\psi(\tau(s),k)\,\tilde\psi(\tilde\tau(s),k)\dd s,\qquad W_0=(\nu\tilde\nu)^{-1/2}.
\]
By Proposition~\ref{prop:to}, $\psi\tilde\psi$ is a sum of four terms: $e^{ik(\tau+\tilde\tau)}$, $e^{ik\tau}\int\tilde Ke^{ik\sigma}\dd\sigma$, $e^{ik\tilde\tau}\int Ke^{ik\sigma}\dd\sigma$ and $\int\!\!\int K\tilde Ke^{ik(\sigma+\sigma')}\dd\sigma\dd\sigma'$. Correspondingly $J=\sum_{i=1}^4J_i$, and each term can be written as $J_i(k)=\int_\R e^{ik\theta}G_i(\theta)\dd\theta$. In the first term we change variables $\theta=\tau(s)+\tilde\tau(s)$, with $\dd\theta/\dd s=\nu+\tilde\nu\ge2\mu_0^{1/2}$, and obtain
\[
\|G_1\|_{L^2}^2=\int_t^1\frac{|g|^2W_0^2}{\nu+\tilde\nu}\dd s\le C\|g\|_{L^2}^2 .
\]
For the other three terms, $|G_i(\theta)|\le C(\|K\|_\infty+\|\tilde K\|_\infty+\|K\|_\infty\|\tilde K\|_\infty)\|g\|_{L^1}$ and the support of $G_i$ has length at most $4\nu_{\max}$, so $\|G_i\|_{L^2}\le C\|g\|_{L^2}$. By Proposition~\ref{prop:to} (see the definition of $\Theta_V$ in Corollary~\ref{cor:sq}), we have $\|K\|_\infty\le\Theta_V$ and $\|\tilde K\|_\infty\le\Theta_{\tilde V}$. Both bounds are at most $\Theta=\sup_{q\in Z}\Theta_V<\infty$. By Plancherel's theorem, $\int_\R|J_i|^2\dd k=2\pi\|G_i\|^2$, which proves the first claim.

The remaining claims: for $k\ge1$, $\omega|DF(q)g|^2=|\int_0^1g\mathcal E|^2$ and $\omega|u(t,k)|^2=|\int_t^1h\Phi(t,\cdot)|^2$ (with $\mathcal E=\Phi(0,\cdot)$ corresponding to $h=0$); for $0<k<1$ we use $|DF(q)g|\le c_1\|g\|_{L^1}$ and $|u|\le c_1\|h\|_{L^1}$.
\end{proof}

\subsection{An exact identity}
\begin{lemma}\label{lem:ident}
Let $q,\ q+h\in Z$ and let $k$ be a nonzero real number. Then
\begin{equation}\label{eq:ident}
R(k)=\frac{u(0)^2}{P(0)}+ik\int_0^1\Bigl(1-\frac{4p^2}{P^2}\Bigr)h\,\mathcal E\dd t-2\int_0^1\frac{u^2}{P^2}\,p'\,\mathcal E\dd t .
\end{equation}
\end{lemma}

\begin{proof}
Using $u'=ik(h-Pu)$, $P'=2p'+u'$ and $\mathcal E'=2ikp\,\mathcal E$,
\[
\Bigl(\frac{u^2\mathcal E}{P}\Bigr)'=\Bigl[\Bigl(\frac{2u}P-\frac{u^2}{P^2}\Bigr)u'-\frac{2u^2p'}{P^2}+\frac{2ikp\,u^2}{P}\Bigr]\mathcal E .
\]
Since $P-u=2p$, we have $\frac{2u}P-\frac{u^2}{P^2}=1-\frac{4p^2}{P^2}$. After inserting $u'=ik(h-Pu)$, the $ik$ terms that do not contain $h$ are $-ik(2u^2-u^3/P)+2ikpu^2/P=-iku^2\bigl(2-\frac{u+2p}{P}\bigr)=-iku^2$. Hence
\[
\Bigl(\frac{u^2\mathcal E}{P}\Bigr)'=-iku^2\mathcal E+ik\Bigl(1-\frac{4p^2}{P^2}\Bigr)h\mathcal E-\frac{2u^2p'}{P^2}\mathcal E .
\]
Integrate over $(0,1)$ and use $u(1)=0$, $\mathcal E(0)=1$ and Lemma~\ref{lem:Rexact}(c), that is, $R=ik\int_0^1u^2\mathcal E$.
\end{proof}

When the background reflection is weak ($|\mathcal R|\ll1$), the first term of \eqref{eq:ident} corresponds, to leading order, to the second-order term of the M\"obius transformation $d=(1-\mathcal R)/(1+\mathcal R)$ between the impedance and the reflection coefficient. Numerically this term dominates the remainder (Section~\ref{sec:num-rem}).

\subsection{A uniform bound on the remainder}
\begin{theorem}\label{thm:rem}
There exists $C$ such that for $q,\ q+h\in Z$ and all $k_n>0$,
\[
\|R\|_{Y_n}\le C\,\|h\|_{H^1(0,1)}\,\|h\|_{L^2(0,1)} .
\]
\end{theorem}

\begin{proof}
For $0<k\le k_*$, Lemma~\ref{lem:Rexact} gives $|R(k)|\le Ck_*^3\|h\|_{L^2}^2$. It remains to estimate the three terms in \eqref{eq:ident} on $k_*\le k\le k_n$, assuming $k_n>k_*$.

Since $\partial_s\Phi=ikP\Phi$ and $h(1)=0$, integration by parts gives
\[
u=\frac hP+u_{\rm w},\qquad u_{\rm w}(x)=\int_x^1\Bigl(\frac hP\Bigr)'(s)\,\Phi(x,s)\dd s .
\]
Write $N_1(h)=\|h\|_\infty+\|h'\|_{L^1}\le C\|h\|_{H^1}$. From $\Rea P\ge2p_*$, $|P'|\le C$ (Lemma~\ref{lem:H}) and \eqref{eq:Phi}, $|u|\le CN_1(h)$. Next, by \eqref{eq:pjost} and Lemma~\ref{lem:jost}, $|p-\nu|\le C/k$ and $p'-\nu'=\frac1{ik}\bigl(\frac{\nu\partial_\tau m}{m}-\frac{\nu'}{2\nu}\bigr)'=O(1/k)$ (using $\partial_\tau^2m=O(1)$), and the same holds for $\tilde p$. Therefore $(h/P)'=(h/(\nu+\tilde\nu))'+\rho_1$ with $|\rho_1|\le C(|h|+|h'|)/k$. Applying Lemma~\ref{lem:planch} to the main part and $|\Phi|\le c_1$ to $\rho_1$, we obtain
\begin{equation}\label{eq:uw}
\sup_{x\in[0,1]}\int_{k_*}^\infty|u_{\rm w}(x,k)|^2\dd k\le C\|h\|_{H^1}^2 .
\end{equation}

The first term satisfies $|u(0)^2/P(0)|\le CN_1(h)|u(0)|$, so by Lemma~\ref{lem:planch} its $Y_n$ norm is at most $CN_1(h)\|h\|_{L^2}$. The last term is at most $C\int_0^1|u|^2\dd t\le CN_1(h)\bigl(\int_0^1|u|^2\dd t\bigr)^{1/2}$, so the square of its $Y_n$ norm is at most
\[CN_1(h)^2\int_0^1\!\!\int\omega|u|^2\dd k\dd t\le CN_1(h)^2\|h\|_{L^2}^2 .\]

The middle term carries a factor $k$. To separate its leading coefficient from the part that decays in the frequency norm, put
\[
 P_0=\nu+\tilde\nu,\quad u_0=\tilde\nu-\nu=h/P_0,\quad
 B=1-4p^2/P^2,\quad B_0=1-4\nu^2/P_0^2.
\]
We have $B=2u/P-(u/P)^2$ and the corresponding identity for $B_0$. All the quotients are bounded uniformly. Since $P-P_0=O(k^{-1})$,
\[
 \frac{u}{P}-\frac{u_0}{P_0}
 =\frac{u_{\rm w}}P+h(P^{-2}-P_0^{-2}),\qquad
 |B-B_0|\le C(|u_{\rm w}|+k^{-1}|h|).
\]
The coefficient $B_0$ is independent of $k$ and $|B_0|\le C|h|$. Thus
$ik\int_0^1hB_0\mathcal E\dd t=-DF(q)(hB_0)$
has $Y_n$ norm at most $C\|h\|_\infty\|h\|_{L^2}$ by Lemma~\ref{lem:planch}. For the difference, $k^2\omega(k)=1$ on this range. Cauchy--Schwarz in $t$ gives
\begin{align*}
 &\int_{k_*}^{k_n}\omega(k)\left|ik\int_0^1h(B-B_0)\mathcal E\dd t\right|^2\dd k\\
 &\qquad\le C\|h\|_{L^2}^2\int_0^1\int_{k_*}^{k_n}|u_{\rm w}(t,k)|^2\dd k\dd t
       +C\|h\|_{L^2}^4\\
 &\qquad\le C\|h\|_{L^2}^2\|h\|_{H^1}^2
\end{align*}
by \eqref{eq:uw}. Combining the bounds and using $H^1(0,1)\subset L^\infty(0,1)$ proves the claim.
\end{proof}

\begin{corollary}\label{cor:rem}
Let $\kappa=2-1/s$. Then for $q,\ q+h\in Z$ and all $k_n>0$,
\[
\|R\|_{Y_n}\le A\,\|h\|_{L^2(0,1)}^{\kappa},\qquad A=C\,M^{1/s} .
\]
\end{corollary}

\begin{proof}
By interpolation, $\|h\|_{H^1}\le C\|h\|_{L^2}^{1-1/s}\|h\|_{H^s}^{1/s}$; then use $\|h\|_{H^s}\le M$.
\end{proof}

\begin{proposition}\label{prop:pw}
There exists $C$ such that $|R(k)|\le C\,\|h\|_{C^1[0,1]}\,\|h\|_{C^2[0,1]}$ for $q,\ q+h\in Z$ and all nonzero real $k$.
\end{proposition}
\begin{proof}
We use the notation of Lemma~\ref{lem:Rexact}. Using $\mathcal E'=2ikp\,\mathcal E$, $u(1)=0$ and $\mathcal E(0)=1$, an integration by parts in Lemma~\ref{lem:Rexact}(c) gives
\begin{equation}\label{eq:Ribp}
R(k)=-\frac{u(0)^2}{2p(0)}-\frac12\int_0^1\Bigl(\frac{u^2}{p}\Bigr)'\mathcal E\dd t .
\end{equation}
Let $|k|\ge1$. From the representation of $u$ in Lemma~\ref{lem:Rexact}(b), $\partial_t\Phi=ikP\Phi$ and $h(1)=0$,
\[
u(x)=-ik\int_x^1h\,\Phi(x,t)\dd t=\frac{h(x)}{P(x)}+\int_x^1\Bigl(\frac hP\Bigr)'\Phi\dd t .
\]
By Lemma~\ref{lem:basic}, $\Rea P\ge2p_*$; by Lemma~\ref{lem:H}, $|P'|\le C$; together with \eqref{eq:Phi} this gives $\|u\|_\infty\le C\|h\|_{C^1}$. Next, $u'=ik(h-Pu)=-ikP\int_x^1\chi_1\,\Phi\dd t$ with $\chi_1=(h/P)'$. Since $h(1)=h'(1)=0$, we have $\chi_1(1)=0$, and one more integration by parts gives
\[
u'(x)=\chi_1(x)+P(x)\int_x^1\Bigl(\frac{\chi_1}P\Bigr)'\Phi\dd t ,
\]
so that $\|u'\|_\infty\le C\|h\|_{C^2}$ by Lemma~\ref{lem:H} ($|P''|\le C$). By \eqref{eq:Ribp}, $|R|\le C(\|u\|_\infty^2+\|u\|_\infty\|u'\|_\infty)\le C\|h\|_{C^1}\|h\|_{C^2}$. For $0<|k|<1$, Lemma~\ref{lem:Rexact}(b)(c) gives $|R|\le c_1^3\|h\|_{L^1}^2\le c_1^3\|h\|_{C^1}\|h\|_{C^2}$.
\end{proof}

\begin{remark}\label{rem:Rstructure}
(i) Theorem~\ref{thm:rem} is an estimate in the $Y_n$ norm and uses two derivatives fewer than the pointwise bound of Proposition~\ref{prop:pw}. (ii) For perturbations concentrated at scale $j$ we have $\|h\|_{H^1}\sim j\|h\|_{L^2}$, so the theorem allows $\|R\|_{Y_n}/\|h\|_{L^2}^2$ to grow linearly in $j$. Interpolation propagates $H^1$ smallness from a sufficiently small $L^2$ error and the uniform $H^s$ bound. Corollary~\ref{cor:rem} makes this dependence explicit.
\end{remark}

\begin{remark}\label{rem:K}
Theorem~\ref{thm:rem} can be strengthened as follows: for $k_n\ge1$,
\[
\|R\|_{Y_n}\le C\,K(h,k_n)\,\|h\|_{L^2},\qquad K(h,k):=\inf_{h=h_1+h_2,\ h_1(1)=0}\bigl(\|h_1\|_{H^1}+k\|h_2\|_{L^2}\bigr).
\]
Indeed, fix a decomposition and denote its cost by $D$. If $D\ge1$, use Lemma~\ref{lem:planch} directly on $R=u(0)-DF(q)h$. Otherwise split the integral for $u$ with the same kernel $\Phi$ into the contributions of $h_1$ and $h_2$. For $k\ge k_*$ write $u=h_1/P+w_1+u_2$. The proof of \eqref{eq:uw} applies to $w_1$ with $h_1$ in place of $h$. Lemma~\ref{lem:planch} gives $\sup_t\|u_2(t,\cdot)\|_{L^2(k_*,k_n)}\le Ck_n\|h_2\|_{L^2}$ when $k_n>k_*$. Also $|u|\le CD$ by the integral formulas. In the middle term use $B_0=2h_1/P_0^2-(h_1/P_0^2)^2$. Then $|B_0|\le CD$ and $|B-B_0|\le C(|w_1|+|u_2|+|h_1|/k)$. The same estimates give $CD\|h\|_{L^2}$, including at low frequencies since $\|h\|_{L^2}\le D$. Take the infimum over decompositions.
\end{remark}

\section{Convergence theorem}\label{sec:conv}

We use the Sobolev estimate of Theorem~\ref{thm:sharp}, proved in Section~\ref{sec:sharp} directly from Section~\ref{sec:ls}. Write $\Cs,C_\beta$ for its two constants, enlarged if necessary to cover both data differences and derivatives, and put $\beta_n=C_\beta k_n^{-s}$. We assume $M>0$, since a singleton $Z$ gives zero error at every step.

\begin{theorem}\label{thm:simple}
Let $q^\dagger\in Z$ and let the data satisfy \eqref{eq:noise}. There are constants $r,c,C,k_\flat,\delta_*,J_*>0$, depending only on $s,\mu_0,q_{\rm ref},R_Z$, with the following property. Let $\|q_{\rm init}-q^\dagger\|_{L^2}\le r$, $0<\delta\le\delta_*$, $k_0\ge k_\flat$, $J_0\ge J_*+\log_4(1/\delta)$, $0\le\alpha_n\le(\beta_n/\Cs)^2$, and
\[
k_{n+1}\le c\,k_n^{\kappa},\qquad\kappa=2-\frac1s,\qquad n=0,\dots,N-1 .
\]
Then the iterates of Algorithm~\ref{alg:rlm} satisfy
\[
\|q_n-q^\dagger\|_{L^2(0,1)}\le C\bigl(\delta+k_n^{-s}\bigr),\qquad n=0,1,\dots,N .
\]
In particular, if $k_N\ge\delta^{-1/s}$, then $\|q_N-q^\dagger\|_{L^2}\le2C\delta$; and with $k_{n+1}=\min(c\,k_n^{\kappa},k_N)$ the number of levels is $O(\log\log k_N)$.
\end{theorem}

\begin{proof}
Take $r$ as below, $k_\flat,\delta_*$ from Corollary~\ref{cor:main}(a), decreasing $\delta_*$ so that also $\delta_*^{\kappa-1}\le c'$, and $c$ from Corollary~\ref{cor:main}(b). Then (F0) and (F1) hold. Since $b_0\ge\gamma_1\delta$, the condition on $J_0$ in Theorem~\ref{thm:main} holds if $J_0\ge\log_4(3r/(2\gamma_1))+\log_4(1/\delta)$. Theorem~\ref{thm:main} gives $\eps_n\le2b_n=2\gamma_1\delta+2\gamma_2k_n^{-s}$. For the number of levels, enlarge $k_\flat$ so that $c\,k_\flat^{\kappa-1}\ge2$; then, as long as $k_{n+1}<k_N$, $\log k_{n+1}=\kappa\log k_n+\log c\ge\kappa'\log k_n$ with $\kappa'=(1+\kappa)/2>1$ for $k_0$ large, so $\log k_n\ge\kappa'^{\,n}\log k_0$ and $k_N$ is reached after $O(\log\log k_N)$ levels.
\end{proof}

The logarithmic startup bound in Theorem~\ref{thm:simple} is convenient when $k_0$ varies. For fixed $k_0$, Theorem~\ref{thm:main} below allows a fixed number of updates since $b_0\ge 2 C_\beta M k_0^{-s}>0$.

Let
\[
a=2\Cs A,\qquad b_n=2\sqrt2\,\Cs\delta+2\beta_nM,\qquad r=(4a)^{-1/(\kappa-1)},
\]
where $A$ is from Corollary~\ref{cor:rem}. By \eqref{eq:noise}, $b_n\ge2\Cs\eta_n+2\beta_nM$, so the update at level $n$ satisfies Lemma~\ref{lem:step} with $b$ replaced by $b_n$. The constants $a$ and $r$ are independent of the frequency, and $b_n=\gamma_1\delta+\gamma_2k_n^{-s}$ with $\gamma_1=2\sqrt2\,\Cs$, $\gamma_2=2C_\beta M$.

\begin{theorem}\label{thm:main}
Let $q^\dagger\in Z$, let the data satisfy \eqref{eq:noise}, and let the frequencies $1\le k_0<\dots<k_N$ satisfy
\begin{enumerate}[label=(F\arabic*),leftmargin=2.5em,start=0]
\item $b_0\le\frac34r$;
\item $a(2b_n)^\kappa\le b_{n+1}$, $n=0,\dots,N-1$.
\end{enumerate}
Let $0\le\alpha_n\le(\beta_n/\Cs)^2$, $\|q_{\rm init}-q^\dagger\|_{L^2}\le r$ and $J_0\ge\log_4\bigl(3r/(2b_0)\bigr)$. Then the errors of Algorithm~\ref{alg:rlm} satisfy
\[
\eps_n\le2b_n=2\gamma_1\delta+2\gamma_2k_n^{-s},\qquad n=0,1,\dots,N .
\]
\end{theorem}

\begin{proof}
By Corollary~\ref{cor:rem} and Theorem~\ref{thm:sharp}, $F_n$ satisfies (A1) and (A2) on $Z$ with constants $\Cs,\beta_n,A$. At level $0$, by (F0) and Lemma~\ref{lem:same}, the error after $J_0$ updates is at most $4^{-J_0}r+\frac43b_0\le2b_0$. We then argue by induction: if $\eps_n\le2b_n$, then Lemma~\ref{lem:step} and (F1) give $\eps_{n+1}\le a(2b_n)^\kappa+b_{n+1}\le2b_{n+1}$.
\end{proof}

\begin{corollary}\label{cor:main}
There exist $c,c',\delta_*,k_\flat>0$ such that:
\begin{enumerate}[label=(\alph*),leftmargin=2em]
\item if $k_0\ge k_\flat$ and $\delta\le\delta_*$, then (F0) holds;
\item if $\delta^{\kappa-1}\le c'$ and $k_{n+1}\le c\,k_n^{\kappa}$ ($n=0,\dots,N-1$), then (F1) holds;
\item let $\bar c>0$ and $\delta>0$. Under the conditions of Theorem~\ref{thm:main}, if $k_N\ge\bar c\,\delta^{-1/s}$, then $\eps_N\le2(\gamma_1+\gamma_2\bar c^{-s})\delta$.
\end{enumerate}
\end{corollary}

\begin{proof}
(a) $b_0=\gamma_1\delta+\gamma_2k_0^{-s}$, and $r$ is a positive constant independent of the frequency. (b) Since $(x+y)^\kappa\le2^{\kappa-1}(x^\kappa+y^\kappa)$,
\[
a(2b_n)^\kappa\le a2^{2\kappa-1}\bigl(\gamma_1^\kappa\delta^\kappa+\gamma_2^\kappa k_n^{-s\kappa}\bigr).
\]
It suffices that the two terms on the right be at most $\gamma_1\delta$ and $\gamma_2k_{n+1}^{-s}$, respectively, that is, $a2^{2\kappa-1}\gamma_1^{\kappa-1}\delta^{\kappa-1}\le1$ and $k_{n+1}\le(a2^{2\kappa-1}\gamma_2^{\kappa-1})^{-1/s}k_n^\kappa$. (c) By Theorem~\ref{thm:main}, $\eps_N\le2\gamma_1\delta+2\gamma_2k_N^{-s}$; then use $k_N^{-s}\le\bar c^{-s}\delta$.
\end{proof}

\begin{remark}\label{rem:compare}
\begin{enumerate}[label=(\roman*),leftmargin=2em]
\item In the bound $2b_N$, increasing $k_N$ decreases the bias bound at fixed pointwise noise. Computational cost is outside this estimate. With $k_{n+1}=\min(k_n^{\varrho},k_N)$, $1<\varrho<\kappa$, the condition of Corollary~\ref{cor:main}(b) holds when $k_0$ is sufficiently large, and the number of levels is $O(\log\log k_N)$.
\item Starting directly on $(0,k_N)$ gives the same local guarantee. Indeed, as long as $a\eps_j^\kappa\ge b_N$, the next error on that band satisfies $\eps_{j+1}\le 2a\eps_j^\kappa$. Since $(2a)^{1/(\kappa-1)}r<1$, it takes $O(\log\log(1/b_N))$ steps as $b_N\to0$ to reach the regime $a\eps_j^\kappa<b_N$. One further step gives $\eps_{j+1}\le2b_N$. Marching saves the use of high frequencies in early steps. The estimate alone gives no reason to expect a larger basin of attraction.
\end{enumerate}
\end{remark}

\subsection{Consequences of two-point stability}\label{sec:cons}
We now use the two-point part of Theorem~\ref{thm:sharp}. Denote its constants by $\Cs'$ and $C_\beta'$, and set $\beta_n'=C_\beta' k_n^{-s}$.

\begin{corollary}[media consistent with the data]\label{cor:consistent}
Let $q^\dagger\in Z$ and let the data satisfy \eqref{eq:noise}. If $k_n\ge1$, $q\in Z$ and $\|F_n(q)-y\|_{Y_n}\le\eta_{\rm fit}$, then
\[
\|q-q^\dagger\|_{L^2}\le\Cs'\bigl(\eta_{\rm fit}+\sqrt2\,\delta\bigr)+\beta_n'M .
\]
In particular, every minimizer of $\|F_n(q)-y\|_{Y_n}$ over $Z$ satisfies $\|q-q^\dagger\|_{L^2}\le2\sqrt2\,\Cs'\delta+\beta_n'M$.
\end{corollary}
\begin{proof}
$\|F_n(q)-F_n(q^\dagger)\|_{Y_n}\le\eta_{\rm fit}+\eta_n$; apply Theorem~\ref{thm:sharp}. A minimizer exists: by Lemma~\ref{lem:planch}, $F_n$ is Lipschitz from $L^2$ to $Y_n$ on $Z$, and $Z$ is bounded and weakly closed in $H^s$, hence compact in $L^2$. For a minimizer, $\eta_{\rm fit}\le\|F_n(q^\dagger)-y\|_{Y_n}=\eta_n$.
\end{proof}

\begin{proposition}[fixed points of the update]\label{prop:stat}
Let $k_n\ge1$, let $C_R$ be the constant of Theorem~\ref{thm:rem} and $\rho_\sharp=(2C_R\Cs')^{-1}$. Let $q\in Z$ be a fixed point of the update, that is, a minimizer of \eqref{eq:step} with $q_{\rm old}=q$ (for any $\alpha_n\ge0$). If $\|q-q^\dagger\|_{H^1}\le\rho_\sharp$, then
\[
\|q-q^\dagger\|_{L^2}\le4\sqrt2\,\Cs'\delta+\tfrac52\beta_n'M .
\]
The radius $\rho_\sharp$ does not depend on $k_n$.
\end{proposition}
\begin{proof}
Since $q$ minimizes the convex objective of \eqref{eq:step} with $q_{\rm old}=q$ over $Z$, and the penalty term has zero derivative at $q$, we have $\langle F_n(q)-y,DF_n(q)(v-q)\rangle_{Y_n}\ge0$ for all $v\in Z$. Take $v=q^\dagger$ and write $e=F_n(q)-F_n(q^\dagger)$, $\xi=y-F_n(q^\dagger)$, and $R=F_n(q^\dagger)-F_n(q)-DF_n(q)(q^\dagger-q)$. Then $\langle e-\xi,-e-R\rangle\ge0$, that is,
\[
\|e\|^2\le\eta_n\|e\|+\|e\|\,\|R\|+\eta_n\|R\| .
\]
By Theorems~\ref{thm:rem} and~\ref{thm:sharp}, with $h=q^\dagger-q$, $\|R\|\le C_R\|h\|_{H^1}\|h\|_{L^2}\le C_R\|h\|_{H^1}(\Cs'\|e\|+\beta_n'M)\le\frac12\|e\|+\theta'$, $\theta'=\beta_n'M/(2\Cs')$. Hence $\frac12\|e\|^2\le(\frac32\eta_n+\theta')\|e\|+\eta_n\theta'$, which gives $\|e\|\le4\eta_n+3\theta'$. By Theorem~\ref{thm:sharp} again, $\|h\|_{L^2}\le\Cs'\|e\|+\beta_n'M\le4\Cs'\eta_n+\frac52\beta_n'M$.
\end{proof}

The fixed points in Proposition~\ref{prop:stat} are exactly the stationary points of the constrained least-squares problem $\min_Z\|F_n(q)-y\|_{Y_n}^2$. The proposition bounds their distance to the truth inside the specified $H^1$ ball. It allows multiple stationary points within the error bound.

\subsection{Sharp bandwidth dependence on Sobolev classes}\label{sec:sharp}
Write $K=k_n$ and $Y_K=Y_n$. The proof below uses the Fourier representations in Section~\ref{sec:ls} and is independent of the iteration.
\begin{theorem}\label{thm:sharp}
Let $D$ denote either $DF(q)h$ for $q\in Z$ and real $h\in H^s(0,1)$ vanishing at the endpoints, or $F(\tilde q)-F(q)$ for $q,\tilde q\in Z$ and $h=\tilde q-q$. There are constants independent of the media and the band such that for every $K\ge1$,
\[
 \|h\|_2\le \Cs\|D\|_{Y_K}+C_\beta K^{-s}\|h\|_{H^s}.
\]
\end{theorem}
\begin{proof}
For the derivative take $\tilde q=q$ in the two Jost factors, keeping $h$ as an independent direction. Put
$r=(\tau+\tilde\tau)/2$, $S=r(1)$, and
$g(r(x))=h(x)/(\sqrt{\nu(x)\tilde\nu(x)}\,r'(x))$ on $[0,S]$, extended by zero.
The exact product representation of Section~\ref{sec:ls} gives
\[
 \widehat G(k)=\frac{i\psi(0,k)\tilde\psi(0,k)}{k}D(k)
 =\int_0^S e^{2ikr}g(r)m(\tau,k)\tilde m(\tilde\tau,k)\dd r .
\]
In the integral, both travel times are evaluated at the point corresponding to the integration variable under the mean travel-time map. The real function $G$ is supported in $[0,2S]$ and $\|h\|_2\le C\|G\|_2$ by the triangular inverse. By concentration on $[0,2\nu_{\max}]$, symmetry and the uniform bound on the factors at zero,
\[
 \|h\|_2\le C\left(\|D\|_{Y_K}+\|\widehat G\|_{L^2(K,\infty)}\right).
\]
Define $\widehat g$ with the same Fourier convention as $\widehat G$. By Lemma~\ref{lem:jost}, $|m\tilde m-1|\le C/k$. Since $\|g\|_{L^1}\le C\|h\|_2$, this gives
$|\widehat G-\widehat g|\le C k^{-1}\|h\|_2$ for $k\ge1$.
Since $r'$ is uniformly positive with bounded first derivative and $h$ has zero trace, $g$ belongs to $H^1(\mathbb R)$ with norm bounded by $C\|h\|_{H^1(0,1)}$. Thus Plancherel gives
\[
 \|\widehat G\|_{L^2(K,\infty)}
 \le C K^{-1/2}\|h\|_2+C K^{-1}\|h\|_{H^1}.
\]
Choose $K_0$ so that the contribution of the first term to the bound for $\|h\|_2$ is at most $\|h\|_2/4$ for $K\ge K_0$. For the second, interpolate on $(0,1)$ and apply Young's inequality with conjugate exponents $s/(s-1)$ and $s$.
\[
 C K^{-1}\|h\|_2^{1-1/s}\|h\|_{H^s}^{1/s}
 \le \tfrac14\|h\|_2+C' K^{-s}\|h\|_{H^s}.
\]
For $1\le K<K_0$ the claim follows from $\|h\|_2\le\|h\|_{H^s}$ by increasing $C_\beta$ to at least $K_0^s$. The zero extension was used only in $H^1$, so no higher order boundary conditions have entered.
\end{proof}

The exponent $s$ comes from interpolation after absorption. If one estimates the full missing tail by Lemma~\ref{lem:tail} instead, the same iteration argument with $\beta_n=C_\beta k_n^{-3/2}$ yields the weaker sufficient bandwidth $k_N\gtrsim\delta^{-2/3}$.

\subsection{Sharpness of the two exponents}
Throughout this subsection we assume that $Z$ contains all sufficiently small $H^s$ perturbations of zero satisfying the endpoint conditions, as for a positive-radius ball centered at zero. Fix a nonnegative nonzero $b\in C_c^\infty(0,1)$ and a sufficiently small fixed $c>0$.

\begin{theorem}\label{thm:bandlower}
The factor $K^{-s}$ in Theorem~\ref{thm:sharp} cannot be replaced by $o(K^{-s})$ with fixed constants, even for the stronger data norm $L^\infty(0,K)$.
\end{theorem}
\begin{proof}
Take $q=0$ and $h=cK^{-s}b(x)\cos(4Kx)$. Translation of the Fourier transform of the zero extension of $b$ gives $\|h\|_{H^s(0,1)}\le Cc$ uniformly in $K$. Indeed, $(1+|\xi\pm4K|^2)^{s/2}\le C_sK^s(1+|\xi|^2)^{s/2}$. Also $K^{2s}\|h\|_2^2\to c^2\|b\|_2^2/2$. In
$DF(0)h=-ik\int h(x)e^{2ikx}\dd x$ both phases have slope at least $2K$ in modulus for $0<k<K$. Repeated integration by parts gives $O_N(K^{1-s-N})$ for each integer $N$. The exact Riccati remainder is bounded by $C K^3\|h\|_1^2=O(K^{3-2s})=o(K^{-s})$ uniformly on this band. Here $3-2s<-s$ since $s>7/2$. Both the derivative and the actual data difference are therefore $o(K^{-s})$ in the supremum norm, hence also in $Y_K$ since $\int_0^K\omega\le2$. Replacing $K^{-s}$ by $o(K^{-s})$ would make the entire right-hand side $o(K^{-s})$.
\end{proof}
This example concerns stability with a uniform Lipschitz constant. The data differences can be small without vanishing.

\begin{theorem}\label{thm:remlower}
For every $\lambda>2-1/s$ there is no constant $C$ independent of $K$ and $h$ such that $\|F(h)-F(0)-DF(0)h\|_{Y_K}\le C\|h\|_2^\lambda$ for all $h\in Z$ and $K\ge1$.
\end{theorem}
\begin{proof}
We add a low-frequency component to the oscillatory perturbation. Its primitive will contribute to the quadratic term at resonance. Let $L\to\infty$ and set
\[
 a=cL^{-s},\qquad h(x)=a b(x)(1+\cos(2Lx)),\qquad K=L+1.
\]
As in Theorem~\ref{thm:bandlower}, $\|h\|_{H^s}\le Cc$ and $\|h\|_2\asymp a$. Write $u=p_h-1$ and let $w$ be its linearization. For $k=L+\xi$, $|\xi|\le1$, Lemma~\ref{lem:Rexact} on $[t,1]$ gives
\[
 w(t)=-ik e^{-2ikt}\int_t^1 h(x)e^{2ikx}\dd x,\quad
 \|u\|_\infty+\|w\|_\infty\le CLa,\quad
 \|u-w\|_\infty\le C L^3a^2 .
\]
The last bound follows by integrating $ik u^2$ against the free phase. Put $R_2=ik\int_0^1 w(t)^2e^{2ikt}\dd t$. Then
\[
 |R-R_2|\le k\|u-w\|_\infty(\|u\|_\infty+\|w\|_\infty)
 \le CL^5a^3=o(L^2a^2),
\]
since $L^3a\to0$. Substituting $w$ and integrating first over $0<t<\min(x,y)$ produces the factor $(1-e^{-2ik\min(x,y)})/(2ik)$. Splitting the square along $x=y$ gives
\[
 R_2=-\frac{k^2}{2}\left[\left(\int_0^1h(x)e^{2ikx}\dd x\right)^2
 -2\int_0^1 h(x)e^{2ikx}\int_0^x h(y)\dd y\dd x\right].
\]
Write $B(x)=\int_0^x b(y)\dd y$, $H(\xi)=\int_0^1 b(x)e^{2i\xi x}\dd x$ and $J(\xi)=\int_0^1 b(x)B(x)e^{2i\xi x}\dd x$. One integration by parts gives $a^{-1}\int_0^x h=B(x)+O(L^{-1})$ uniformly in $x$. In $a^{-1}h(x)e^{2ikx}$ the term $b(x)e^{2i\xi x}/2$ survives integration. The other two phases have slopes $2L+2\xi$ and $4L+2\xi$, so their integrals against either $1$ or $B$ are $O(L^{-1})$ uniformly for $|\xi|\le1$. Hence
\[
 R/(k^2a^2)=-\tfrac12\big(H(\xi)^2/4-J(\xi)\big)+o(1).
\]
Since $J(0)=B(1)^2/2$, the limit at $\xi=0$ is $B(1)^2/8>0$. Continuity and uniform convergence give $|R|\ge c_bL^2a^2$ on $|\xi|\le d$ for some fixed $0<d<1$ and all large $L$. The positive constants $c_b,c_b'$ below may depend on $b$ and $c$ but are independent of $L$ and $\xi$. Thus
\[
 \|R\|_{Y_K}^2\ge c_b^2L^4a^4\int_{L-d}^{L+d}k^{-2}\dd k
 \ge (c_b')L^2a^4.
\]
Now $La^2=c^{1/s}a^{2-1/s}$ and $\|h\|_2\asymp a\to0$. Dividing by $\|h\|_2^\lambda$ proves the assertion.
\end{proof}
This proves sharpness of the remainder exponent. It does not bound the largest successful frequency jump of a particular algorithm.

\section{Numerical experiments}\label{sec:num}

We compare marching with repeated updates on the final band. For both oscillatory profiles in Table~\ref{tab:osc}, a direct start succeeds where one update per level fails.

\subsection{Setting}\label{sec:num-setting}
The forward problem is solved by the fourth-order Runge--Kutta method from $x=1$ to $x=0$; data are generated on $2000$ grid cells and the reconstruction uses $800$ cells. $DF$ is computed according to Lemma~\ref{lem:lin}.\footnote{$\int_0^tp$ is computed by the trapezoidal rule; in runs where the iterates may leave the region $1+q>0$ (the last four rows of Table~\ref{tab:direct} and the jump medium in Section~\ref{sec:num-smooth}) this quadrature is unreliable, and we use $\mathcal E=(\phi_+(t)/\phi_+(0))^2$ instead.} The true media are
\[
q^\dagger=Q\,(4x(1-x))^2(1+0.3\cos5x),\qquad Q=1,4,8,
\]
which match the background in $C^1$ at the endpoints, have a jump of $q''$ there, and belong to the class of Section~\ref{sec:setting}.
\begin{itemize}[leftmargin=2em]
\item \emph{Discretization and constraints.} The reconstruction is represented as $q=\sum_{j\le64}c_j\,4x(1-x)\sin(j\pi x)$, which satisfies the endpoint conditions automatically. The $H^s$ norm is approximated by $\sum_jc_j^2(1+j^2\pi^2)^{s}$ with $s=4.5$; this is only heuristic, since for $q^\dagger$ this norm is dominated by the high modes and diverges as the truncation index grows. We take $q_{\rm ref}=q_{\rm init}=0$ and $R_Z$ equal to $1.5$ times the corresponding norm of $q^\dagger$ (a priori information); in the runs we checked, the ball constraint is active at every level. The lower bound $1+q\ge\mu_0=0.5$ is imposed at $101$ equispaced points. The constrained subproblems are solved by SLSQP.
\item \emph{Data and algorithm.} The frequency grid runs from $0.25$ to $64$ with step $0.25$. The noise has random phase, $\xi(k_j)=\delta e^{2\pi i\zeta_j}$ with $\zeta_j$ independent and uniformly distributed on $[0,1]$. We take $\alpha_n=0$. Unless stated otherwise, the frequency sequence is
\[
2,3,4,5,6,8,10,12,14,16,20,24,28,32,40,48,56,64,
\]
with $J_0=10$ updates at the first level. We report the relative $L^2$ error $\|q-q^\dagger\|_{L^2}/\|q^\dagger\|_{L^2}$.
\item \emph{Scope of the experiments.} The relative error after the first level ranges from $0.25$ to $0.92$. The runs start at zero, use a sampled constraint and solve a finite-dimensional problem. We have no guarantee that the initial guess lies within the radius in Theorem~\ref{thm:simple}.
\end{itemize}

\subsection{Error recursion and frequency jumps}\label{sec:num-rec}

\begin{figure}[t]
\centering
\includegraphics[width=\textwidth]{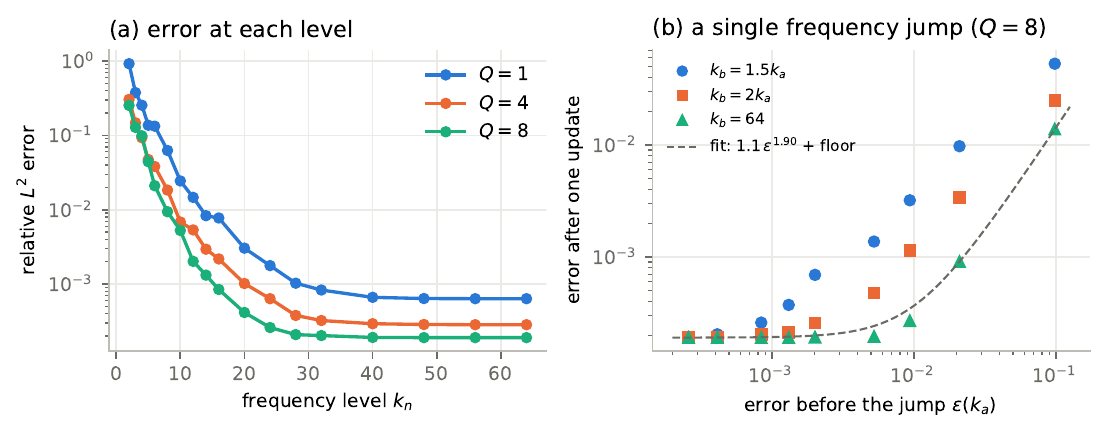}
\caption{(a) Relative $L^2$ error of the constrained RLM after one update per level ($J_0=10$ updates at the first level), $\delta=10^{-3}$. (b) Error after marching to $k_a$ and then jumping once to $k_b$ ($Q=8$); the dashed line is the curve through the two points with $k_b=64$ that exceed $3$ times the noise floor.}\label{fig:rec}
\end{figure}

Figure~\ref{fig:rec}(a) shows the error after one update per level for $\delta=10^{-3}$. For all three contrasts the noise floor is reached at $k\approx30$ to $40$, and the final errors are $6.4\cdot10^{-4}$, $2.8\cdot10^{-4}$ and $1.9\cdot10^{-4}$.

To examine the structure of the recursion $\eps_{n+1}\le a\eps_n^\kappa+b_{n+1}$, we first march with the above sequence up to $k_a$ and then perform a single update at level $k_b$ (Figure~\ref{fig:rec}(b), $Q=8$). For jumps to $k_b=64$, only the two points $k_a=4,6$ have an error after the update exceeding $3$ times the noise floor (the final error $1.90\cdot10^{-4}$ of the full sequence). The largest jump is $4\to64$ (a factor of $16$): after one update the error drops from $9.9\cdot10^{-2}$ to $1.4\cdot10^{-2}$; there is no divergence, but the noise floor is not reached either.

The larger errors after jumps to smaller bands are consistent with a finite-band bias. Two points above the noise floor cannot identify the exponent of an upper bound.

Concerning the starting level, we also performed $J_0$ updates directly at $k=64$ starting from $q_{\rm init}=0$ (Table~\ref{tab:direct}). For $Q=1,4$, $J_0=10$ already gives the same final error as the marching; for $Q=8$ and $s=4.5$, $J_0=10$ is not enough and $J_0=30$ is. Without the lower-bound constraint (last four rows of Table~\ref{tab:direct}), the iterates leave the region $1+q>0$ temporarily in most runs ($\min(1+q)$ as low as $-41.6$), but they all return by themselves and reach the same error. So in these examples the lower-bound constraint is not necessary; our theory assumes that the iterates stay in $Z$ and does not cover this situation.

\begin{table}[t]
\centering
\caption{Final relative $L^2$ errors for the direct start at $k=64$ and for level-by-level marching ($\delta=10^{-3}$).}\label{tab:direct}
\begin{tabular}{lccc}
\toprule
Setting & Marching & Direct, $J_0=10$ & Direct, $J_0=30$\\
\midrule
$Q=1$, $s=4.5$, lower bound & $6.4\cdot10^{-4}$ & $6.4\cdot10^{-4}$ & $6.4\cdot10^{-4}$\\
$Q=4$, $s=4.5$, lower bound & $2.8\cdot10^{-4}$ & $2.8\cdot10^{-4}$ & $2.8\cdot10^{-4}$\\
$Q=8$, $s=4.5$, lower bound & $1.9\cdot10^{-4}$ & $0.13$ & $1.9\cdot10^{-4}$\\
$Q=8$, $s=4.5$, no lower bound & $1.9\cdot10^{-4}$ & $1.7\cdot10^{-3}$ & $1.9\cdot10^{-4}$\\
$Q=8$, $s=3$, no lower bound & $1.9\cdot10^{-4}$ & $1.9\cdot10^{-4}$ & $1.9\cdot10^{-4}$\\
$Q=8$, $s=2$, no lower bound & $1.9\cdot10^{-4}$ & $1.9\cdot10^{-4}$ & $1.9\cdot10^{-4}$\\
$Q=8$, $s=1$, no lower bound & $1.9\cdot10^{-4}$ & $1.9\cdot10^{-4}$ & $1.9\cdot10^{-4}$\\
\bottomrule
\end{tabular}
\end{table}

The media above are all non-oscillatory. To probe the limits of the theory we also consider the oscillatory media $q^\dagger=A_{\rm o}(4x(1-x))^2(1+0.8\sin(20\pi x))$, whose amplitude is moderate but whose $H^1$ norm is large (Table~\ref{tab:osc}, $\delta=10^{-4}$). Here both constraints are active. Marching with one update per level fails for both amplitudes; with three updates per level it recovers for $A_{\rm o}=0.5$ but not for $A_{\rm o}=1$; starting directly at $k=64$ succeeds for both, with errors $27\delta$ and $22\delta$. The conditions of the theorem are not satisfied here. We do not know the cause of the failure; one possible factor is that the constraint radius is very large, so that the constraint is almost ineffective at the low-frequency levels.

\begin{table}[t]
\centering
\caption{Final relative $L^2$ errors for the oscillatory media $q^\dagger=A_{\rm o}(4x(1-x))^2(1+0.8\sin(20\pi x))$ ($\delta=10^{-4}$; constrained subproblems solved by second-order cone programming). The marching entries are sensitive to the solver settings: ``$\approx1$'' means $0.8$ to $1.2$, ``not recovered'' means $0.3$ to $0.5$, and the entry $2.7\cdot10^{-3}$ is obtained only when all subproblems are solved accurately. The direct start gives the same results for $J_0=10$ and $30$.}\label{tab:osc}
\begin{tabular}{cccccc}
\toprule
$A_{\rm o}$ & $\max|q^\dagger|$ & $\|q^\dagger\|_{H^1}$ & Marching, $1$ per level & Marching, $3$ per level & Direct at $k=64$\\
\midrule
$0.5$ & $0.90$ & $11.4$ & $\approx1$ & $2.7\cdot10^{-3}$ & $2.7\cdot10^{-3}$\\
$1$ & $1.79$ & $22.8$ & $\approx1$ & not recovered & $2.2\cdot10^{-3}$\\
\bottomrule
\end{tabular}
\end{table}

\subsection{Second-order remainder and smoothness of the medium}\label{sec:num-rem}
\begin{figure}[htbp]
\centering
\includegraphics[width=0.62\textwidth]{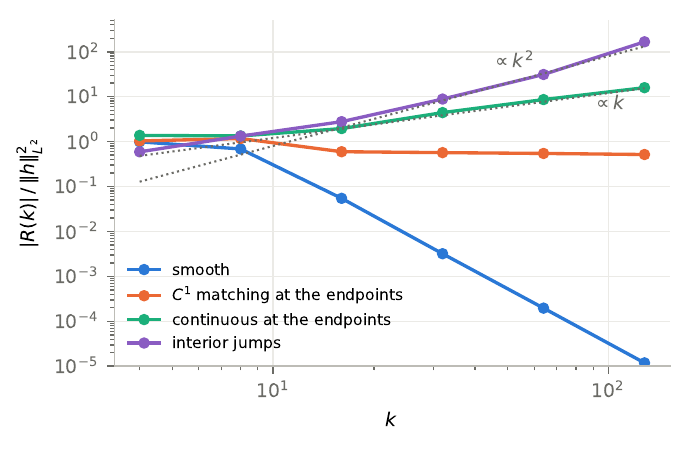}
\caption{Dependence of the second-order remainder $|R(k)|/\|h\|_{L^2}^2$ on the smoothness of the background. Dotted lines: reference slopes $k$ and $k^2$.}\label{fig:rem}
\end{figure}

Figure~\ref{fig:rem} shows $|R(k)|/\|h\|_{L^2}^2$ as a function of $k$ for $h=0.05\sin(\pi x)(4x(1-x))^6$ (which vanishes to high order at the endpoints and is smoother than a general perturbation in $Z-Z$); $k$ goes up to $128$, beyond the band used for the reconstructions. The background media are: the smooth $(4x(1-x))^6(1+0.3\cos5x)$; $(4x(1-x))^2(1+0.3\cos5x)$, with $C^1$ matching at the endpoints; $(4x(1-x))(1+0.3\cos5x)$, merely continuous at the endpoints; and $(4x(1-x))^6(0.6+0.6\cdot\mathbf 1_{(0.4,0.65)})$, with interior jumps.\footnote{These computations use $4000$ grid cells; $DF(q)h$ is computed by central differences with step $10^{-5}$, and all slopes are fitted to the four points $k=16,32,64,128$.} We observe:
\begin{itemize}[leftmargin=2em]
\item smooth background: $R$ decays rapidly;
\item $C^1$ matching at the endpoints (the class of this paper): $R$ is bounded uniformly in $k$ (fitted slope $-0.07$ for $k\ge16$), in agreement with Proposition~\ref{prop:pw};
\item merely continuous at the endpoints: $R$ grows roughly like $k$ (slope $1.00$), in agreement with Remark~\ref{rem:ell};
\item interior jumps: $R$ grows roughly like $k^2$ (slope $1.95$).
\end{itemize}

Next we fix the smooth background $0.6\varpi\sin^2(3\pi x)+0.3\varpi$, where $\varpi(x)=\exp(1-1/(1-(2x-1)^2))$ is a bump function, and vary the frequency content of the perturbation $h=a_h\varpi(x)\sin(j\pi x)$, $j=1,4,16,32$. For $j=16,32$, $|R(k)|$ is largest near the Bragg frequency $2k\bar\nu\approx j\pi$ ($\bar\nu$ being the mean of $\nu$), where $\max_k|R|/\|h\|^2$ is about $50$ and $150$. In this auxiliary experiment we used the weight $\min(1,k^{-1})$ in place of $\omega$. With this choice the ratio of $\|R\|$ to $\|DF(q)h\|^2$ stays between $0.5$ and $1.5$.

Finally we test the form of Theorem~\ref{thm:rem}. The backgrounds are the media with $Q=1,8$; the perturbations are the single mode $4x(1-x)\sin(\pi x)$ or random combinations of the modes $4x(1-x)\sin(j\pi x)$ with $j$ in $1$--$4$, $8$--$16$, $24$--$48$ or $60$--$90$; the $L^2$ amplitudes range from $0.01$ to $0.2$ and the band limits are $k_n=8,32,96$. The largest value of $\|R\|_{Y_n}/(\|h\|_{H^1}\|h\|_{L^2})$ is $0.27$, attained for the single mode $j=1$; for fine-scale perturbations the ratio is always much smaller (at most $0.032$ for $k_n=96$). Once the band covers the Bragg frequency, the ratio of the $Y_n$ norm of the first term of \eqref{eq:ident} to that of the remainder is $0.82$ to $1.07$, so the two norms are comparable. This comparison alone does not quantify cancellation among the terms.

\subsection{Linearized stability constants}\label{sec:num-ls}
Here we test whether the constant in Theorem~\ref{thm:ls} is independent of the frequency. For the background with $C^1$ matching at the endpoints ($Q=1$), on the subspace spanned by the first $\ell$ modes $\sin(j\pi x)$ we compute
\[
\sup_h\|h\|_{L^2}\Big/\Bigl(\int_1^{K_{\max}}|DF(q)h|^2k^{-2}\dd k\Bigr)^{1/2},
\]
that is, the reciprocal of the smallest singular value of the discretized operator (Table~\ref{tab:ls}; only data in $[1,K_{\max}]$ are used, so the tail plays no role). By Lemma~\ref{lem:fourier}, the band $[1,K_{\max}]$ can resolve about $2K_{\max}T_1/\pi$ modes. Within the resolvable range the constant is $1.26$ to $1.33$ and hardly changes with $\ell$ and $K_{\max}$; beyond this range it increases sharply. This agrees with Theorem~\ref{thm:ls}: the constant is independent of the frequency and the defect term cannot be removed. For other backgrounds (merely continuous at the endpoints, smooth, contrast multiplied by $4$), with $K_{\max}=80$ and $\ell\le48$, the constant lies between $1.18$ and $2.75$, and it grows with the contrast.

\begin{table}[t]
\centering
\caption{Linearized stability constants ($C^1$ matching at the endpoints, $Q=1$, $T_1\approx1.2$). Values above $10^{10}$ are limited by rounding errors, and only a lower bound is given.}\label{tab:ls}
\begin{tabular}{lcccccc}
\toprule
Band & $\ell=8$ & $16$ & $24$ & $32$ & $48$ & $64$\\
\midrule
$[1,16]$ (about $12$ resolvable modes) & 1.26 & 41 & $8\cdot10^{6}$ & $>10^{10}$ & $>10^{10}$ & $>10^{10}$ \\
$[1,32]$ (about $24$ resolvable modes) & 1.26 & 1.28 & 1.33 & $2.9\cdot10^{3}$ & $>10^{10}$ & $>10^{10}$ \\
\bottomrule
\end{tabular}
\end{table}

\paragraph{Two-point stability.} To illustrate Theorem~\ref{thm:global} we take seven media that are far apart: $q=0$, the three media of Section~\ref{sec:num-setting}, the two oscillatory media of Table~\ref{tab:osc}, and $q=-0.4(4x(1-x))^2$ (a common $Z$ containing them all has a large radius, so the theoretical constants are large). For the $21$ pairs, with $L^2$ distances between $0.25$ and $4.5$, the ratio $\|\tilde q-q\|_{L^2}/\|F_n(\tilde q)-F_n(q)\|_{Y_n}$ at $k_n=64$ lies between $0.80$ and $1.26$. At $k_n=8$ and $16$ it lies between $0.81$ and $1.27$, except for the pair ($Q=1$, $A_{\rm o}=1$), where it is $2.5$, presumably because the band does not yet cover the Bragg frequency $10\pi/\bar\nu\approx26$--$28$ of the oscillatory medium.

\subsection{Error versus noise level}\label{sec:num-delta}
\begin{figure}[htbp]
\centering
\includegraphics[width=0.62\textwidth]{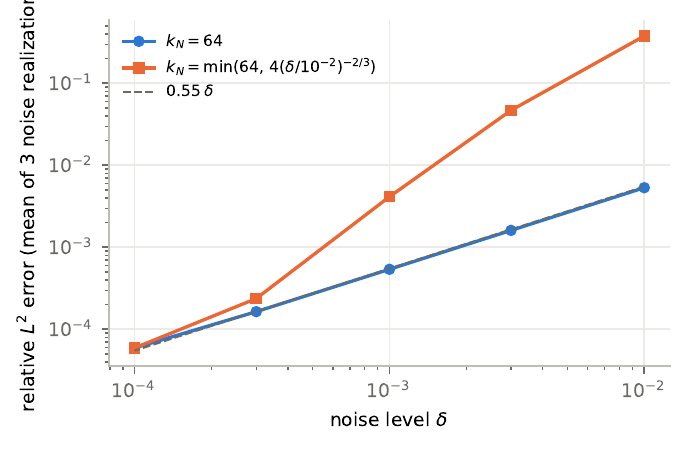}
\caption{Final error versus noise level ($Q=1$). Dashed line: $0.55\,\delta$.}\label{fig:delta}
\end{figure}

For $Q=1$ we averaged the final relative errors over three realizations at each noise level $\delta=10^{-2},3\cdot10^{-3},10^{-3},3\cdot10^{-4},10^{-4}$ (Figure~\ref{fig:delta}). At $k_N=64$ the ratios of the error to $\delta$ were $0.53,0.54,0.54,0.55,0.59$, respectively. The comparison curve uses $k_N=\min(64,4(\delta/10^{-2})^{-2/3})$, rounded to the grid. This rule comes from the elementary tail estimate of Section~\ref{sec:ls}. For the three largest noise levels it uses only frequencies up to $4$, $9$ and $18.5$, respectively, and the errors are appreciably larger. Neither curve measures the worst-case exponent in Theorem~\ref{thm:sharp}.

\subsection{Influence of the smoothness of the medium}\label{sec:num-smooth}
Here we consider less smooth media. The discretization differs slightly from the one above: the basis functions are $\sin(j\pi x)$ (without enforcing zero derivatives at the endpoints), the constraint is an $H^s$-type ball in the sine basis (so $s$ here is not comparable with that of Table~\ref{tab:direct}), no lower bound is imposed, and $\delta=10^{-5}$. The media are $(4x(1-x))^{m_e}(1+0.3\cos5x)$, $m_e=1,2,3,6$ ($m_e=1$ is merely continuous at the endpoints, and $m_e=2$ is $q^\dagger$ with $Q=1$), and the medium with interior jumps of Section~\ref{sec:num-rem}. Let $e_{\rm bl}(k)$ be the relative $L^2$ error of the best band-limited approximation that keeps only the resolvable sine modes ($j\le2kT_1/\pi$).
\begin{itemize}[leftmargin=2em]
\item \emph{Merely continuous and $C^1$ at the endpoints.} With $s=3$ the errors at $k=64$ are $6.3\cdot10^{-5}$ and $1.6\cdot10^{-4}$, of the same order as $e_{\rm bl}(64)=3.8\cdot10^{-5}$ and $1.3\cdot10^{-4}$, and the decay slopes are close to those of $e_{\rm bl}$. The medium that is merely continuous at the endpoints lies outside the theory of Section~\ref{sec:conv}, but in this example it is reconstructed equally well.
\item \emph{A residual error independent of $\delta$.} For the smoother media $m_e=3,6$, the absolute errors at $k=64$ are $3\cdot10^{-5}$ to $5\cdot10^{-5}$, much larger than $e_{\rm bl}$; they remain essentially unchanged when $\delta$ is reduced to $10^{-7}$, and they are not discretization errors of the forward problem. This is not a plateau: the error still decreases roughly like $k^{-2}$ up to $k=64$, consistent with the bias term of Theorem~\ref{thm:main}, which is independent of $\delta$ and decays with $k_n$.
\item \emph{Constraint too weak.} With $s=1$, the errors of the first two media at $k=64$ are still about $2\cdot10^{-2}$.
\item \emph{Interior jumps.} Here $q^\dagger$ lies in no constraint set with $s\ge1/2$. With $s=1,1.5$ the error at $k=64$ is about $0.1$, about twice $e_{\rm bl}(64)=0.049$; with $s=2,3$ the iterates stay in the region $1+q<0$ for a long time and the reconstruction fails (errors $0.62$ and $39$).
\end{itemize}

\section{Discussion}\label{sec:disc}

The distinction between resolution and initialization is clearest in Table~\ref{tab:osc}. For the larger oscillatory profile, even three steps per level leave a relative error between $0.3$ and $0.5$. Starting on the final band gives $2.2\cdot10^{-3}$. Both runs use the same final data. Theorem~\ref{thm:sharp} bounds the error of any admissible medium that fits those data, but it gives no criterion for deciding whether the iteration will find one from a distant starting point. The sharpness of the remainder exponent likewise leaves open how far a particular iterate can jump.

Two features of the experiment deserve attention. First, the constraint radius uses the norm of the true medium. For a highly oscillatory profile that radius can be large enough to impose little restriction on the coarse modes. Second, an interior jump changes the high-frequency behavior of the reflected field. The example in Section~\ref{sec:num-rem} exhibits nearly quadratic growth of the pointwise remainder. The Liouville potential then falls outside the class used in our proof. A direct analysis of the reflection coefficient, along the lines of layer stripping \cite{SWG96}, may be more appropriate for such media.

In higher dimensions the obstacle to repeating the argument is the representation of a pair of fields by a triangular integral operator in a single travel-time variable. For a radial medium each angular mode leads to a one-dimensional equation, but a useful stability estimate would have to account for the dependence on angular momentum.

\appendix
\section{Transformation operators}\label{app:to}

This appendix sketches the proofs of the transformation operator representation used in Sections~\ref{sec:ls} and~\ref{sec:rem} and of \eqref{eq:sq}. Below, $V$ is the potential in \eqref{eq:schr}: bounded and supported in $[0,T_1]$. These results are classical for $V\in L^1$: Proposition~\ref{prop:to} is the representation $m(\tau,k)=1+\int_0^\infty B(\tau,y)e^{2iky}\dd y$ with the bound $|B(\tau,y)|\le e^{\Sigma_1(\tau)}\Sigma_0(\tau+y)$ of \cite[\S2, Lemma~3]{DT79}, after the change of variables $\sigma=\tau+2y$, $K(\tau,\sigma)=\frac12B(\tau,\frac{\sigma-\tau}2)$; see also \cite{Mar86}.

\begin{proposition}\label{prop:to}
There exists a continuous real function $K(\tau,\sigma)$ on $0\le\tau\le T_1$, $\sigma\ge\tau$, with $K=0$ for $\tau+\sigma\ge2T_1$, such that
\[
\psi(\tau,k)=e^{ik\tau}+\int_\tau^{2T_1-\tau}K(\tau,\sigma)e^{ik\sigma}\dd\sigma,\qquad |K(\tau,\sigma)|\le\tfrac12\Sigma_0\bigl(\tfrac{\tau+\sigma}2\bigr)e^{\Sigma_1(\tau)},
\]
where $\Sigma_0(x)=\int_x^{T_1}|V|$ and $\Sigma_1(x)=\int_x^{T_1}(t-x)|V(t)|\dd t$. We extend $K$ by zero outside this domain when it occurs under an integral.
\end{proposition}

\begin{proof}
In characteristic coordinates, $K$ satisfies the integral equation
\[
K(\tau,\sigma)=\frac12\int_{\frac{\tau+\sigma}2}^{\infty}V(t)\dd t+\int_{\frac{\tau+\sigma}2}^{\infty}\dd t_1\int_0^{\frac{\sigma-\tau}2}V(t_1-t_2)\,K(t_1-t_2,t_1+t_2)\dd t_2 .
\]
By successive approximations, the $j$-th term is at most $\frac12\Sigma_0((\tau+\sigma)/2)\Sigma_1(\tau)^j/j!$. Since $\Sigma_1(\tau)\le T_1\|V\|_{L^1}$ for $0\le\tau\le T_1$, the series converges uniformly and gives the stated bound. The support property is obtained by induction on the successive approximations: the first term vanishes when $\frac{\tau+\sigma}2\ge T_1$; in the second term the sum of the two arguments of $K$ is $2t_1\ge\tau+\sigma$, so if one approximation vanishes for $\tau+\sigma\ge2T_1$, so does the next. Inserting the representation, one checks that the right-hand side satisfies the Volterra integral equation equivalent to \eqref{eq:schr} and equals $e^{ik\tau}$ for $\tau\ge T_1$; the claim follows by uniqueness. Since $V$ is real, so is $K$.
\end{proof}

\begin{corollary}\label{cor:sq}
The identity \eqref{eq:sq} holds with
\[
L(\tau,\vartheta)=4K(\tau,2\vartheta-\tau)\mathbf 1_{\{\vartheta\le T_1\}}+2\int K(\tau,\sigma)K(\tau,2\vartheta-\sigma)\dd\sigma ,
\]
where the last integral is over those $\sigma$ for which the arguments of both factors $K$ lie in the support. By Proposition~\ref{prop:to}, $\|K\|_\infty\le\Theta_V:=\frac12\|V\|_{L^1}e^{T_1\|V\|_{L^1}}$, hence $|L|\le\Lambda:=4\Theta_V+4T_1\Theta_V^2$.
\end{corollary}

\begin{proof}
Square the representation of Proposition~\ref{prop:to}: in the cross term change variables $\vartheta=(\tau+\sigma)/2$, and in the quadratic term $\vartheta=(\sigma+\sigma')/2$.
\end{proof}

\medskip
\noindent\textit{Use of generative AI.} Generative AI tools were used in the preparation of this paper. The authors take full responsibility for its content.


\begin{thebibliography}{99}
\bibitem{Bao22} G. Bao, \emph{Mathematical analysis and numerical methods for inverse scattering problems}, in: Proceedings of the International Congress of Mathematicians 2022, Vol.~7, EMS Press, 2023, 5034--5055.
\bibitem{BLLT15} G. Bao, P. Li, J. Lin, F. Triki, \emph{Inverse scattering problems with multi-frequencies}, Inverse Problems 31 (2015), 093001.
\bibitem{BLW03} G. Bao, J. Liu, H.-C. Wei, \emph{Recursive linearization of an inverse medium problem}, in: H. G. W. Begehr et al.\ (eds.), Progress in Analysis, Vol.~II (Proc. 3rd ISAAC Congress, Berlin 2001), World Scientific, 2003, 1423--1435.
\bibitem{BT10} G. Bao, F. Triki, \emph{Error estimates for the recursive linearization of inverse medium problems}, J. Comput. Math. 28 (2010), 725--744.
\bibitem{BT20} G. Bao, F. Triki, \emph{Stability for the multifrequency inverse medium problem}, J. Differential Equations 269 (2020), 7106--7128.
\bibitem{BdHFS16} E. Beretta, M. V. de Hoop, F. Faucher, O. Scherzer, \emph{Inverse boundary value problem for the Helmholtz equation: quantitative conditional Lipschitz stability estimates}, SIAM J. Math. Anal. 48 (2016), 3962--3983.
\bibitem{Chen92} Y. Chen, \emph{On the inverse scattering problem for the Helmholtz equation in one dimension}, Ph.D. thesis, Yale University, 1992.
\bibitem{Chen97} Y. Chen, \emph{Inverse scattering via Heisenberg's uncertainty principle}, Inverse Problems 13 (1997), 253--282.
\bibitem{CR92} Y. Chen, V. Rokhlin, \emph{On the inverse scattering problem for the Helmholtz equation in one dimension}, Inverse Problems 8 (1992), 365--391.
\bibitem{dHQS12} M. V. de Hoop, L. Qiu, O. Scherzer, \emph{Local analysis of inverse problems: H\"older stability and iterative reconstruction}, Inverse Problems 28 (2012), 045001.
\bibitem{dHQS15} M. V. de Hoop, L. Qiu, O. Scherzer, \emph{An analysis of a multi-level projected steepest descent iteration for nonlinear inverse problems in Banach spaces subject to stability constraints}, Numer. Math. 129 (2015), 127--148.
\bibitem{DT79} P. Deift, E. Trubowitz, \emph{Inverse scattering on the line}, Comm. Pure Appl. Math. 32 (1979), 121--251.
\bibitem{HLZ26} Z. Han, Y. Liang, H. Zhao, \emph{Iterative truncated SVD for inverse scattering problems}, preprint, arXiv:2610.25726, 2026.
\bibitem{LP61} H. J. Landau, H. O. Pollak, \emph{Prolate spheroidal wave functions, Fourier analysis and uncertainty -- II}, Bell System Tech. J. 40 (1961), 65--84.
\bibitem{LeanRepo} Y. Wang, \emph{RLM-inverse-medium-lean: Lean~4 formalization of ``Sharp stability estimates and recursive linearization for the one-dimensional multi-frequency inverse medium problem''}, version 1.0.0, Zenodo, 2026. \url{https://github.com/Yanbo-Wang-SH/RLM-inverse-medium-lean}, \url{https://doi.org/10.5281/zenodo.25528664}
\bibitem{Mar86} V. A. Marchenko, \emph{Sturm--Liouville Operators and Applications}, Birkh\"auser, Basel, 1986.
\bibitem{ST12} M. Sini, N. T. Th\`anh, \emph{Inverse acoustic obstacle scattering problems using multifrequency measurements}, Inverse Probl. Imaging 6 (2012), 749--773.
\bibitem{ST15} M. Sini, N. T. Th\`anh, \emph{Regularized recursive Newton-type methods for inverse scattering problems using multifrequency measurements}, ESAIM: Math. Model. Numer. Anal. 49 (2015), 459--480.
\bibitem{SP61} D. Slepian, H. O. Pollak, \emph{Prolate spheroidal wave functions, Fourier analysis and uncertainty -- I}, Bell System Tech. J. 40 (1961), 43--63.
\bibitem{SWG96} J. Sylvester, D. Winebrenner, F. Gylys-Colwell, \emph{Layer stripping for the Helmholtz equation}, SIAM J. Appl. Math. 56 (1996), 736--754.
\bibitem{TK19} N. T. Th\`anh, M. V. Klibanov, \emph{Solving a 1-D inverse medium scattering problem using a new multi-frequency globally strictly convex objective functional}, J. Inverse Ill-Posed Probl. 28 (2020), 693--711.
\end{thebibliography}
\end{document}